\documentclass[leqno,11pt]{amsart}
\usepackage{amssymb, amsmath, color,mathrsfs,enumerate}
\allowdisplaybreaks[4]
\usepackage{color}
\DeclareMathAlphabet{\mathpzc}{OT1}{pzc}{m}{it}
\let\pa=\partial

\let\al=\alpha
\let\f=\frac
\let\d=\delta

\def\th{\theta}
\def\lam{\lambda}

\def\cO{{\mathcal O}}

\def\cI{{\mathcal I}}

\def\Re{\mathop{\rm Re}\nolimits}

\def\h{{\rm h}}
\def\dive{{\mathop{\rm div}\nolimits}\,}

\def\nablah{\nabla_{\rm h}}

\def\ut{u^\theta}
\def\vt{v^\theta}

\def\eqdef{\buildrel\hbox{\footnotesize def}\over =}
\def\N{\mathop{\mathbb N\kern 0pt}\nolimits}
\def\T{\mathop{\mathbb T\kern 0pt}\nolimits}
\def\R{\mathop{\mathbb R\kern 0pt}\nolimits}
\def\Z{\mathop{\mathbb Z\kern 0pt}\nolimits}
\def\C{\mathop{\mathbb C\kern 0pt}\nolimits}

\newcommand{\andf}{\quad\hbox{and}\quad}

\newtheorem{thm}{Theorem}[section]
\newtheorem{lem}{Lemma}[section]
\newtheorem{rmk}{Remark}[section]

\numberwithin{equation}{section}

\begin{document}
\title[Rigidity to N-S with finite Fourier expansions]
{The rigidity of periodic solutions to Navier-Stokes equations with finite Fourier expansions}

\author[X. Li]{Xingyu Li}
\address[X. Li]{Universit\`{a} degli Studi di Trieste, Dipartimento di Matematica, Informatica e Geoscienze, Italy.}
\email{xingyuli92@gmail.com}

\author[Y. Liu]{Yanlin Liu}
\address[Y. Liu]{School of Mathematical Sciences,
Laboratory of Mathematics and Complex Systems,
MOE, Beijing Normal University, 100875 Beijing, China.}
\email{liuyanlin@bnu.edu.cn}

\author[P. Zhang]{Ping Zhang}
\address[P. Zhang]{State Key Laboratory of Mathematical Sciences,
Academy of Mathematics \& Systems Science,
The Chinese Academy of Sciences, Beijing, 100190, China,
and School of Mathematical Sciences,
University of Chinese Academy of Sciences, Beijing 100049, China.}
\email{zp@amss.ac.cn}

\date{\today}

\maketitle

\begin{abstract}
In this paper, we investigate the finite-energy solutions to the incompressible Navier-Stokes equations in $\R^{d-1}\times\T$ $(d=2,3)$, whose Fourier expansions in the periodic variable $x_d$ are finite on an initial time interval. We prove that, in the 2-D case and in the 3-D axisymmetric case (allowing swirl), such a solution must be independent of $x_d$, and it is actually a heat flow. We also show that the axisymmetric assumption cannot be dropped: for every positive integer $N$, there is a smooth finite-energy solution to the 3-D Navier-Stokes equations whose velocity has precisely the axial frequencies $\pm N$.
\end{abstract}




\setcounter{equation}{0}
\section{Introduction}\label{Secintro}

In this paper, we investigate the expansions of the periodic solutions to the following incompressible Navier-Stokes equations (N-S for short):
\begin{equation}\label{NSp}
\left\{
\begin{aligned}
&\pa_t u+ u\cdot\nabla u-\Delta u+\nabla P= 0,
\qquad(t,x)\in\R^+\times(\R^{d-1}\times\T),\\
&\dive u=0,\\
& u|_{t=0} =u_{\rm in},
\end{aligned}
\right.
\end{equation}
where the space dimension $d=2$ or $3$, $u$ stands for the velocity field of the fluid and $P$ for the scalar pressure, which guarantees the divergence-free condition of the velocity field.

It is well-known that, if initially $u_{\rm in}$ is periodic in $x_d$ and regular enough, then the corresponding strong solution is also periodic in $x_d$.
Moreover, as pointed out by Foias and Temam \cite{FT}, this solution becomes analytic as long as $t>0$. Later, more and more works extended \cite{FT} by allowing the initial data in larger spaces, or improving the analyticity radius, see for instance \cite{CGZ,GK,HS,HZ22,Le04}. The analyticity of strong solutions will be used throughout the proof part of this paper. Here we only superficially use it to expand $u$ into Fourier series as
\begin{equation}\label{uFourierh}
u(t,x)=u_0(t,x_\h)+\sum_{k\in\N^+}
\Bigl(u_k(t,x_\h)\cos k x_d
+v_k(t,x_\h)\sin k x_d\Bigr).
\end{equation}
Throughout this paper, we always use subscript $\h$ to denote the first $d-1$ variables, for instance $x_\h\eqdef(x_1,\cdots,x_{d-1})$ and $\nablah\eqdef(\pa_1,\cdots,\pa_{d-1})$.

Unlike the heat equation, where the set of periodic frequencies present at $t>0$ is exactly the same as the initial one.
For N-S, the interactions in quadratic terms can couple different frequencies. Precisely, the coefficient of $\cos kx_d$ in $u\cdot\nabla u$ is
\begin{align*}
\f12\sum_{k_1+k_2=k}
&\Big[(u_{k_1}^{\rm h}\cdot\nabla_{\rm h})u_{k_2}-(v_{k_1}^{\rm h}\cdot\nabla_{\rm h})v_{k_2}+k_2\big(u_{k_1}^d v_{k_2}+v_{k_1}^d u_{k_2}\big)\Big]\\
&+\f12\sum_{|k_1-k_2|=k}
\Big[(u_{k_1}^{\rm h}\cdot\nabla_{\rm h})u_{k_2}
+(v_{k_1}^{\rm h}\cdot\nabla_{\rm h})v_{k_2}
+k_2\big(u_{k_1}^d v_{k_2}-v_{k_1}^d u_{k_2}\big)\Big],
\end{align*}
which shows that $k_1$ and $k_2$ modes
can contribute to $k_1\pm k_2$ modes.

Let us see how this interaction reaches arbitrarily high frequencies. Consider the two-wave initial vorticity on
$\T^2$ with the following initial vorticity. The datum is obtained from the Euler stream function in \cite[Eq.~(2)]{PMFB06} by interchanging the coordinates and applying $-\Delta$:
$$
\omega(0,x)=\cos x_2+4\cos2x_1,
\quad\text{where}\quad
\omega=\partial_1u^2-\partial_2u^1.
$$
Only frequencies $0$ and $1$ in $x_2$ appear initially. Let $a_m(t)$
be the coefficient of $\cos(2x_1+mx_2)$ in $\omega(t)$. The $s$-th time derivative at zero contains sums of at most $s+1$ initial wave vectors: each use of the quadratic term adds at most one, and diffusion term changes none. Since parallel waves do not interact, the only
sequence contributing at order $m$ is
$$
 (2,0)\longrightarrow(2,1)\longrightarrow\cdots\longrightarrow(2,m).
$$
For the unit waves $\cos x_2$ and $\cos(2x_1+jx_2)$, the corresponding velocity fields are $(-\sin x_2,0)$ and $\f{\sin(2x_1+jx_2)}{4+j^2}(-j,2)$ respectively. Then it is not difficult to calculate that the two cross terms
in $-u\cdot\nabla\omega$ sum to
$$
 -2\left(1-\frac1{4+j^2}\right)\sin x_2\sin(2x_1+jx_2).
$$
The coefficient of $\cos(2x_1+(j+1)x_2)$ is therefore
$1-\frac1{4+j^2}$. Starting with $a_0(0)=4$ gives
$$a_m^{(s)}(0)=0\quad(0\le s<m),\andf
 a_m^{(m)}(0)=4\prod_{j=0}^{m-1}\left(1-\frac1{4+j^2}\right)>0,
 \quad m\geq1.$$
Each $a_m$ is therefore nonzero for sufficiently small $t>0$. By time analyticity for $t>0$, the union of their zero sets in
$(0,\infty)$ is at most countable. In particular, no finite expansion in
$x_2$ can persist on any open time interval.
\smallskip

What can prevent this generation of higher modes? For \eqref{uFourierh} to stop at $N$ throughout an interval, the
interactions producing each $N<k\leq 2N$ must add up to a pressure gradient in that interval.

The simplest cancellation occurs when the entire quadratic term vanishes.
For example, consider the following shear flow on $\T^d$ or $\R^{d-1}\times\T$ (see \cite{BF05}):
\begin{equation}\label{exBF05}
u^1(t,x)=\sum_{k=1}^{n}
\frac{e^{-tk^2}}{k^2}\cos kx_d,
\quad u^j=0\ (2\le j\le d),\quad P=0,
\end{equation}
where $n$ can be either finite or $\infty$.
Since $u^1$ is independent of $x_1$, we have
$$
\dive u=\partial_1u^1=0,\qquad
(u\cdot\nabla)u=u^1\partial_1u=0,\qquad
\partial_tu=\partial_d^2u=\Delta u,
$$
so \eqref{exBF05} solves N-S with vanishing convection.

One may think the example in \eqref{exBF05} is too special, as it actually solves heat equation.
Let us consider the following solution to N-S on $\T^3$ or $\R^2\times\T$ (see \cite{BTW12}):
$$
\begin{gathered}
u=(0,u^2(t,x_1,x_3),u^3(t,x_1)),\quad
u^2=\sum_{k=1}^{n}\Bigl(a_k(t,x_1)\cos kx_3
+b_k(t,x_1)\sin kx_3\Bigr),\quad
P=0,\\
\text{satisfying}\quad\pa_tu^3=\pa_1^2 u^3,\quad
\pa_tu^2+u^3\pa_3 u^2=(\pa_1^2+\pa_3^2)u^2.
\end{gathered}
$$
The coefficients of $u^3\pa_3 u^2$ at frequency $k$ is $-ka_k u^3$ or $kb_k u^3$.
Since $u^3$ contains only the zeroth mode, its interaction with the $k$-th mode produces only the $k$-th mode. Thus, although the nonlinear term does not vanish, no new axial frequencies are generated.

Both examples have finite energy on $\T^d$, but any nonzero profile has infinite energy on $\R^{d-1}\times\T$
because it is independent of at least one spacial variable. This partially answered why we consider $\R^{d-1}\times\T$. And it is reasonable to raise the following question.

\textbf{Question:} Let $u$ be a finite-energy solution to N-S on $\R^{d-1}\times\T$ with expansion \eqref{uFourierh}.
Suppose that for some $N\in\N^+$ and some $T>0$ the velocity satisfies
$$ u_k(t)=v_k(t)=0,\quad\forall\ k>N,\ 0<t<T.$$
Then must $u$ be independent of $x_d$, i.e. there is only 0th mode in the expansion \eqref{uFourierh}?
\smallskip

A related rigidity theorem arose in the study of 2-D Euler flows with partial damping. Elgindi, Hu and \v{S}ver\'ak \cite{EHS17} showed that on $\T^2$, after removal of the constant mean velocity, every Euler solution with finite Fourier expansion on some time interval is stationary, and its nonzero frequencies lie on a line through the origin or on a circle centered there. Kishimoto and Yoneda \cite{KY22} classified 3-D Euler flows with finite Fourier support and also treated the viscous case in their Theorem~5.1. In contrast, we restrict only the frequencies in the $x_d$ variable, allowing a continuum of possible horizontal frequencies on $\R^{d-1}$.

\smallskip

Our first result concerns the easy case when $d=2$, which states as follows.

\begin{thm}\label{thm1}
{\sl Consider \eqref{NSp} with $d=2$ and $u_{\rm in}\in L^2(\R\times\T)$. Let $u$ be the corresponding Leray-Hopf solution (see \cite{Leray,Prodi}), which is smooth for $t>0$ and can be written as
\begin{equation}\label{uFourier}
u(t,x)=u_0(t,x_1)+\sum_{k\in\N^+}
\Bigl(u_k(t,x_1)\cos k x_2
+v_k(t,x_1)\sin k x_2\Bigr).
\end{equation}
If there exists some $N\in\N^+$ and some $T>0$ such that
$$u_k(t)=v_k(t)=0,\quad\forall\ k>N,~t\in[0,T],$$
then the initial data must be in the following form
$$u|_{t=0}=(0,\varphi(x_1))$$
for some $\varphi\in L^2(\R)$,
and $u(t,x)=\bigl(0,e^{t\pa_1^2}\varphi(x_1)\bigr)$ for all $t>0$.
}\end{thm}

Now let us turn to the 3-D case. It is natural to guess that, if the Fourier series is finite, then this solution must be independent of $x_3$. More precisely, it must be in the form
$u(t,x)=(u^1,u^2,u^3)(t,x_\h)$ such that $(u^1,u^2)(t,x_\h)$ solves 2-D N-S, and $u^3(t,x_\h)$ satisfies the following transport-diffusion equation:
$$\pa_t u^3+u^1\pa_1 u^3
+u^2\pa_2 u^3-(\pa_1^2+\pa_2^2)u^3=0.$$

Surprisingly, this conjecture fails in general. For $N\in\N^+$ and $\sigma_0>0$, set
$$\sigma(t)=\frac{\sigma_0}{1+2\sigma_0t},\quad
 G(t,x_\h)=\frac{ e^{-N^2t}}{1+2\sigma_0t}
\exp\left(-\frac{\sigma(t)}{2}|x_\h|^2\right)
~\text{where }~ x_\h=(x_1,x_2).
$$
Consider the velocity and pressure
\begin{equation}\label{helsol}
\begin{aligned}
 u^1(t,x)&=N\,G(t,x_\h)\sin Nx_3,\qquad
 u^2(t,x)=N\,G(t,x_\h)\cos Nx_3,\\
 u^3(t,x)&=-\sigma(t)G(t,x_\h)
 \big(x_1\cos(Nx_3)-x_2\sin Nx_3\big),\\
P(t,x)&=-\frac{N^2}{2}G(t,x_\h)^2.
\end{aligned}
\end{equation}
Indeed, $u^3=\partial_1G\cos Nx_3-\partial_2G\sin Nx_3$ and $(\pa_t-\Delta_{\h})G=-N^2G$. Hence
$$
 \dive u=0,\quad (\pa_t-\Delta)u=0,\quad
 (u\cdot\nabla)u=-N^2\sigma(t)G(t,x_\h)^2\,(x_1,x_2,0)=-\nabla P.
$$
Thus \eqref{helsol} is a smooth finite-energy solution of \eqref{NSp} with precisely the frequencies $\pm N$ in $x_3$. It has helical symmetry: for every planar rotation $R_\alpha$,
$$
 u\!\left(t,R_\alpha x_\h,x_3-\frac{\alpha}{N}\right)
   =\big(R_\alpha (u^1,u^2)(t,x_\h,x_3),\,u^3(t,x_\h,x_3)\big).
$$

However, if we restrict ourselves in the class of axisymmetric solutions, the anticipated rigidity is true.
The axisymmetric solution means
$$u(t,x)=u^r(t,r,z)e_r+u^\theta(t,r,z)e_\theta
+u^z(t,r,z)e_z,$$
where $(r,\theta,z)$ are the cylindrical coordinates in $\R^3$
so that $x=(r\cos\theta,r\sin\theta,z)$,  and
$$e_r=(\cos\theta,\sin\theta,0),\ e_\theta=(-\sin\theta,\cos\theta,0),\ e_z=(0,0,1),\ r=\sqrt{x_1^2+x_2^2}.$$
In this case, we can reformulate \eqref{NSp} in cylindrical coordinates as:
\begin{equation}\label{axiNS}
\left\{\begin{split}
& \pa_t u^r+(u^r\pa_r+u^z\pa_z) u^r-(\pa_r^2+\pa_z^2+\frac 1r\pa_r-\frac{1}{r^2})u^r-\frac{(u^\theta)^2}{r}+\pa_r P=0,\\
& \pa_t \ut+(u^r\pa_r+u^z\pa_z) \ut-(\pa_r^2+\pa_z^2+\frac 1r\pa_r-\frac{1}{r^2})u^\theta+\frac{u^r u^\theta}{r}=0,\\
& \pa_t u^z+(u^r\pa_r+u^z\pa_z) u^z-(\pa_r^2+\pa_z^2+\frac 1r\pa_r)u^z+\pa_z P=0,
\qquad(r,z)\in\R^+\times\T,\\
& \pa_r u^r+\frac 1r u^r+\pa_z u^z=0,\\
& u|_{t=0} =u_{\rm in}.
\end{split}\right.
\end{equation}

For an axisymmetric velocity field, the axial Fourier coefficients depend
only on $t$ and $r$. If $N>0$ is the highest axial frequency of the velocity,
then at each fixed time the equations at frequency $2N$ reduce to a system
of ordinary differential equations in $r$. This system together with the equations at the remaining frequencies gives the following rigidity result.

\begin{thm}\label{thm2}
{\sl Let $u_{\rm in}\in L^2(\R^2\times\T)$ be axisymmetric and divergence-free, and let $u$ be an axisymmetric Leray-Hopf solution to \eqref{axiNS}, which can be written as
\begin{equation}\label{usquare}
u^\square(t,r,z)=u^\square_0(t,r)+\sum_{k\in\N^+}
\Bigl(u^\square_k(t,r)\cos k z
+v^\square_k(t,r)\sin k z\Bigr),
\end{equation}
where $\square$ can be $r,~\th$ or $z$.
If there exists some $N\in\N^+$ and some $T>0$ such that
\footnote{As we know, 2-D Leray-Hopf solution is actually the strong solutions, as we have mentioned in Theorem \ref{thm1}. This is not true for 3-D in general. However, in Theorem \ref{thm2}, this Leray-Hopf solution has finite expansion in $z$ variable, so both $u$ and $\pa_z u$ are in the energy class $L^\infty(0,T;L^2)\cap L^2(0,T;H^1)$. Then this solution is actually smooth at least on $(0,T]$.}
\begin{equation}\begin{split}\label{finite3}
&u_k^\square=v^\square_k=0,\quad\forall\ k>N,~t\in[0,T],
\end{split}\end{equation}
then the initial data must be in the following form
$$u|_{t=0}=\varphi^\th(r)e_\th+\varphi^z(r)e_z,$$
where $\sqrt{r}\varphi^\th(r),\sqrt{r}\varphi^z(r)\in L^2(\R^+)$, and
\begin{equation}\label{heatsol}
u(t,x)=e^{t(\pa_r^2+\frac 1r\pa_r-\frac{1}{r^2})}\varphi^\th(r)e_\th+e^{t(\pa_r^2+\frac 1r\pa_r)}\varphi^z(r)e_z,
\quad\forall\ t\geq0.
\end{equation}
}\end{thm}

\begin{rmk}\label{rmksharp}
Neither viscosity nor finite energy can be omitted from Theorem \ref{thm2}. We give counterexamples in Section \ref{sec5}: the stationary Euler flows in \textup{(a)} are smooth and
have finite energy; the viscous flows in \textup{(b)} are smooth on the
whole cylinder but have infinite energy.
\end{rmk}

\begin{rmk}
The role of axisymmetry here differs from its role in the classification
of steady $(-1)$-homogeneous solutions on $\R^3\setminus\{0\}$.
Tian and Xin \cite{TX} showed that every nontrivial smooth axisymmetric
solution in that class belongs to the Landau family \cite{Landau};
\v{S}ver\'{a}k \cite{Sverak} proved the same classification without
assuming axisymmetry. In the present problem, the example \eqref{helsol} shows
that the conclusion of Theorem \ref{thm2} fails even for a smooth
finite-energy helical solution with axial Fourier support
exactly $\{-N,N\}$.
\end{rmk}

\subsection*{Organization of the paper}
Section \ref{sec2} proves the 2-D case, namely Theorem \ref{thm1}.
Section \ref{sec3} proves the axisymmetric case, namely Theorem \ref{thm2}.
Section \ref{sec4} gives an independent proof of the no-swirl case, which does not require the explicit solutions to the ODE.
Section \ref{sec5} gives the counterexamples in Remark \ref{rmksharp}. Appendix \ref{appW0} proves the exclusion of the highest Whittaker mode used in Section \ref{sec3}.

\section{Proof of Theorem \ref{thm1}}\label{sec2}

Suppose that some positive mode in \eqref{uFourier} is not identically zero on $(0,T]$. Choosing the largest such $N$, we have
\begin{equation}\label{2.1}
u(t,x)=u_0(t,x_1)+\sum_{k=1}^N
\Bigl(u_k(t,x_1)\cos k x_2
+v_k(t,x_1)\sin k x_2\Bigr),
\end{equation}
and at least one of $u_N$ and $v_N$ is not identically zero on $(0,T]$. Let us also denote
\begin{equation}\label{2.2}
P(t,x)=\sum_{k=0}^\infty
\Bigl(P_k(t,x_1)\cos k x_2
+Q_k(t,x_1)\sin k x_2\Bigr),
\end{equation}
Substituting \eqref{2.1} and \eqref{2.2} into \eqref{NSp}, and consider the part of $2N$ frequency, we get
\begin{equation}\label{2.3}
\f12\bigl(u_N^1\pa_1 u_N^1-v_N^1\pa_1 v_N^1\bigr)
+\f12\bigl(u_N^2Nv_N^1+v_N^2Nu_N^1\bigr)
+\pa_1P_{2N}=0,
\end{equation}
\begin{equation}\label{2.4}
\f12\bigl(u_N^1\pa_1 u_N^2-v_N^1\pa_1 v_N^2\bigr)
+\f12\bigl(u_N^2Nv_N^2+v_N^2Nu_N^2\bigr)
+2NQ_{2N}=0,
\end{equation}
\begin{equation}\label{2.5}
\f12\bigl(u_N^1\pa_1 v_N^1+v_N^1\pa_1 u_N^1\bigr)
+\f12\bigl(-u_N^2Nu_N^1+v_N^2Nv_N^1\bigr)
+\pa_1Q_{2N}=0,
\end{equation}
\begin{equation}\label{2.6}
\f12\bigl(u_N^1\pa_1 v_N^2+v_N^1\pa_1 u_N^2\bigr)
+\f12\bigl(-u_N^2Nu_N^2+v_N^2Nv_N^2\bigr)
-2NP_{2N}=0,\quad\forall\ t\in(0,T].
\end{equation}
And the divergence-free condition gives
\begin{equation}\label{2.7}
\pa_1u_N^1+Nv_N^2=0,\qquad
\pa_1v_N^1-Nu_N^2=0.
\end{equation}

In view of \eqref{2.7}, we can deduce from \eqref{2.3} that
$$2\pa_1P_{2N}=-u_N^1\bigl(\pa_1u_N^1+Nv_N^2\bigr)
 +v_N^1\bigl(\pa_1v_N^1-Nu_N^2\bigr)=0,$$
which means that for any fixed $t\in(0,T]$, $P_{2N}$ is actually a constant.

On the other hand, it is well-known that the solutions with finite energy to 2-D N-S are actually smooth and belong to $H^1(\R\times\T)$ for any $t>0$, and Plancherel's identity guarantees both
$u_N(t)$ and $v_N(t)$ are in $H^1(\R)$. Then we can deduce from \eqref{2.6} that
$$P_{2N}=\f1{4N}\bigl(u_N^1\pa_1 v_N^2+v_N^1\pa_1 u_N^2\bigr)
+\f1{4N}\bigl(-u_N^2Nu_N^2+v_N^2Nv_N^2\bigr)
\in L^1(\R),\quad\forall\ t\in(0,T].$$
Thus there must be $P_{2N}=0$ on $(0,T]$. Substituting this into \eqref{2.6} leads to
\begin{equation}\label{2.8}
u_N^1\pa_1 v_N^2+v_N^1\pa_1 u_N^2
-u_N^2Nu_N^2+v_N^2Nv_N^2=0.
\end{equation}
Then by multiplying \eqref{2.8} with $N$, and replacing $Nu_N^2$ and $Nv_N^2$ by $\pa_1v_N^1$ and $-\pa_1u_N^1$ respectively, we obtain
\begin{equation}\label{2.9}
-u_N^1\pa_1^2 u_N^1+v_N^1\pa_1^2 v_N^1
-|\pa_1v_N^1|^2+|\pa_1u_N^1|^2=0,
\quad\forall\ t\in(0,T].
\end{equation}
Exactly along the same line, we can use \eqref{2.4} and \eqref{2.5} to deduce $Q_{2N}=0$ and
\begin{equation}\label{2.10}
u_N^1\pa_1^2 v_N^1+v_N^1\pa_1^2 u_N^1
-2\pa_1u_N^1\pa_1v_N^1=0,
\quad\forall\ t\in(0,T].
\end{equation}

Now let us fix some $t\in(0,T]$, and denote
$$f(x_1)\eqdef u_N^1(t,x_1),\quad
g(x_1)\eqdef v_N^1(t,x_1).$$
Then \eqref{2.9} and \eqref{2.10} can be written as
\begin{equation}\label{2.11}
\left\{
\begin{aligned}
&ff''-|f'|^2=gg''-|g'|^2,\\
&fg''+gf''-2f'g'=0,
\end{aligned}
\right.
\end{equation}

Now let us introduce $\rho(x_1)=\sqrt{f^2(x_1)+g^2(x_1)}$. If $\rho\equiv0$, there is nothing to prove. Otherwise, let $J$ be a connected component of the open set $\{x_1\in\R:\rho(x_1)>0\}$, and on $J$ we can introduce a smooth function $\phi(x_1)$ such that
$$f(x_1)=\rho(x_1)\cos\phi(x_1),
\quad g(x_1)=\rho(x_1)\sin\phi(x_1).$$
Then \eqref{2.11} can be rewritten as
\begin{equation}\label{2.12}
\left\{
\begin{aligned}
&(\rho\rho''-|\rho'|^2)\cos2\phi
-\rho^2\phi''\sin2\phi=0,\\
&(\rho\rho''-|\rho'|^2)\sin2\phi
+\rho^2\phi''\cos2\phi=0.
\end{aligned}
\right.
\end{equation}
Clearly \eqref{2.12} implies
$$\rho\rho''-|\rho'|^2=0,\quad \rho^2\phi''=0.$$
The first equation gives $(\ln\rho)''=0$ on $J$. Thus
\begin{equation}\label{2.13}
\rho(x_1)=C_0 e^{C_1x_1},\quad\text{where $C_0>0$ and $C_1$ are some constants}.
\end{equation}
As \eqref{2.13} is positive at any finite endpoint of $J$, while $\rho$ vanishes there, we must have $J=\R$.

On the other hand, the condition $f,~g\in L^2(\R)$ implies $\rho\in L^2(\R)$, which together with \eqref{2.13} is impossible. Hence $\rho\equiv0$, and thus $f=g=0$, namely $u_N^1=v_N^1=0$. Then \eqref{2.7} implies that $u_N=v_N=0$ for all $t\in(0,T]$, a contradiction.

Now we have proved that in the expansion \eqref{uFourier}, all the terms with positive Fourier mode are zero, namely the solution $u=u_0(t,x_1)$ on $(0,T]$. Then the divergence-free condition reads $\pa_1 u_0^1(t,x_1)=0$, i.e. $u_0^1$ is a constant for any fixed $t\in(0,T]$. This together with the fact that $u_0\in L^\infty(0,T;L^2(\R))$ guarantees that $u_0^1$ vanishes on $(0,T]$. Combining this with the fact that
$$\int_{\R\times\T}|u(t,x)-u_{\rm in}|^2\,dx\rightarrow0\quad\text{as}\quad t\rightarrow0^+,$$
which is required for Leray-Hopf solution, we know actually $u_0^1$ vanishes on $[0,T]$.
Thus $u(t,x)=u_0^2(t,x_1) e_2$ on $[0,T]$, and it is not difficult to verify that $u_0^2$ satisfies
$$\pa_t u_0^2-\pa_1^2 u_0^2=0$$
on $[0,T]$. As a result, we have proved that
$u(t,x)=\bigl(0,e^{t\pa_1^2}u_{\rm in}^2(x_1) \bigr)$ on $[0,T]$, and obviously this actually holds for all $t>0$. This completes the proof of Theorem \ref{thm1}.

\section{Proof of Theorem \ref{thm2}}\label{sec3}

Our aim is to show that, in the expansion \eqref{usquare}, there exists only zeroth Fourier mode on $[0,T]$.
If not, which together with the conditions that the Fourier series is finite, we can assume that there exists some $N\in\N^+$ such that
\begin{equation}\label{3.1}
u^\square(t,r,z)=u_0^\square(t,r)+\sum_{k=1}^N
\Bigl(u_k^\square(t,r)\cos k z
+v_k^\square(t,r)\sin k z\Bigr),
\end{equation}
and at least one of $u_N$ and $v_N$ is not identically zero on $(0,T)$.

\subsection{Derivation of the ODEs}
Let us also denote
\begin{equation}\label{3.2}
P(t,r,z)=\sum_{k=0}^\infty
\Bigl(P_k(t,r)\cos k z
+Q_k(t,r)\sin k z\Bigr).
\end{equation}
Substituting \eqref{3.1} and \eqref{3.2} into \eqref{axiNS}, and considering the part of $2N$ frequency, we get
\begin{equation}\begin{split}\label{3.3}
&\f12\bigl(u_N^r\pa_r u_N^r-v_N^r\pa_r v_N^r
+u_N^z Nv_N^r+v_N^z Nu_N^r\bigr)
-\f1{2r}\bigl(|\ut_N|^2-|\vt_N|^2\bigr)
+\pa_r P_{2N}=0,\\
&\f12\bigl(u_N^r\pa_r v_N^r+v_N^r\pa_r u_N^r
-u_N^z Nu_N^r+v_N^z Nv_N^r\bigr)
-\f{\ut_N\vt_N}{r}+\pa_r Q_{2N}=0
\end{split}\end{equation}
for the $e_r$ part, and
\begin{equation}\begin{split}\label{3.4}
&\f12\bigl(u_N^r\pa_r u_N^\th-v_N^r\pa_r v_N^\th
+u_N^z Nv_N^\th+v_N^z Nu_N^\th\bigr)
+\f1{2r}\bigl(u^r_N\ut_N-v^r_N\vt_N\bigr)=0,\\
&\f12\bigl(u_N^r\pa_r v_N^\th+v_N^r\pa_r u_N^\th
-u_N^z Nu_N^\th+v_N^z Nv_N^\th\bigr)
+\f1{2r}\bigl(u^r_N\vt_N+v^r_N\ut_N\bigr)=0
\end{split}\end{equation}
for the $e_\th$ part, and
\begin{equation}\begin{split}\label{3.5}
&\f12\bigl(u_N^r\pa_r v_N^z+v_N^r\pa_r u_N^z
-u_N^z Nu_N^z+v_N^z Nv_N^z\bigr)
-2NP_{2N}=0,\\
&\f12\bigl(u_N^r\pa_r u_N^z-v_N^r\pa_r v_N^z
+2 Nu_N^zv_N^z\bigr)
+2NQ_{2N}=0
\end{split}\end{equation}
for the $e_z$ part, and the divergence-free condition gives
\begin{equation}\label{3.6}
Nv_N^z=-\pa_ru_N^r-\f{u^r_N}{r},\qquad
Nu_N^z=\pa_rv_N^r+\f{v^r_N}{r}.
\end{equation}

By substituting \eqref{3.6} into \eqref{3.4}, we obtain
\begin{equation}\begin{split}\label{3.7}
&u^r_N\pa_r u^\th_N-u^\th_N\pa_r u^r_N=v^r_N\pa_r v^\th_N
-v^\th_N\pa_r v^r_N,\\
&u^r_N\pa_r v^\th_N-v^\th_N\pa_r u^r_N=-v^r_N\pa_r u^\th_N
+u^\th_N\pa_r v^r_N.
\end{split}\end{equation}

Next, we deduce from \eqref{3.5} and \eqref{3.6} that
\begin{align*}
P_{2N}&=\f1{4N}(u_N^r\pa_r v_N^z+v_N^r\pa_r u_N^z)
+\f14(|v_N^z|^2-|u_N^z|^2)\\
&=\f1{4N^2}\Bigl(-u_N^r\pa_r
\bigl(\pa_ru_N^r+\f{u^r_N}{r}\bigr)
+v_N^r\pa_r\bigl(\pa_rv_N^r+\f{v^r_N}{r}\bigr)\Bigr)
+\f14(|v_N^z|^2-|u_N^z|^2)\\
&=\f1{4N^2}\Bigl(-u_N^r\pa_r^2u_N^r
+v_N^r\pa_r^2v_N^r
+\bigl(\f1{r^2}-\f{\pa_r}{2r}\bigr)
\bigl(|u^r_N|^2-|v^r_N|^2\bigr)\Bigr)
+\f14(|v_N^z|^2-|u_N^z|^2),
\end{align*}
and similarly
\begin{align*}
Q_{2N}&=\f1{4N}(-u_N^r\pa_r u_N^z+v_N^r\pa_r v_N^z)-\f12 u_N^z v_N^z\\
&=\f1{4N^2}\Bigl(-u_N^r\pa_r^2v_N^r
-v_N^r\pa_r^2u_N^r
+\bigl(\f1{r^2}-\f{\pa_r}{2r}\bigr)
\bigl(2u^r_N v^r_N\bigr)\Bigr)
-\f12 u_N^z v_N^z.
\end{align*}
Substituting these two equalities and \eqref{3.6} into \eqref{3.3}, we can get
\begin{equation}\begin{split}\label{3.8}
&\f{2N^2}r\bigl(|u^r_N|^2-|v^r_N|^2
+|u^\th_N|^2-|v^\th_N|^2\bigr)
+\pa_r\bigl(u_N^r\pa_r^2u_N^r
-v_N^r\pa_r^2v_N^r\bigr)\\
&\qquad\qquad-\pa_r\bigl(|\pa_r u^r_N|^2-|\pa_rv^r_N|^2\bigr)
-\pa_r\Bigl(
\f{2(|u^r_N|^2-|v^r_N|^2)}{r^2}
+\f{\pa_r(|u^r_N|^2-|v^r_N|^2)}{2r}\Bigr)=0,\\
&\f{2N^2}r\bigl(2u^r_Nv^r_N
+2u^\th_Nv^\th_N\bigr)
+\pa_r\bigl(u_N^r\pa_r^2v_N^r
+v_N^r\pa_r^2u_N^r\bigr)\\
&\qquad\qquad-\pa_r\bigl(2\pa_r u^r_N\pa_rv^r_N\bigr)
-\pa_r\Bigl(
\f{4u^r_Nv^r_N}{r^2}
+\f{\pa_r(2u^r_Nv^r_N)}{2r}\Bigr)=0.
\end{split}\end{equation}

On the signed $x_1$-axis, a rotation by $\pi$ changes the sign of both horizontal components and preserves the vertical component. Thus the smooth extensions of $u^r,u^\theta$ in $r$ are odd and that of $u^z$ is even. For fixed $t\in(0,T)$ and $r>0$, it is reasonable to set
\begin{equation}\label{3.9}
u^r_N(r)=ra(\xi),\quad v^r_N(r)=rb(\xi),
\quad u^\th_N(r)=rc(\xi),\quad v^\th_N(r)=rd(\xi),\quad\text{where}\quad\xi=r^\al
\end{equation}
for some $\al$ to be determined later.
Substituting \eqref{3.9} into \eqref{3.7} and \eqref{3.8} gives
\begin{equation*}
\left\{
\begin{aligned}
&\al r\xi(ac'-a'c-bd'+b'd)=0,\\
&\al r\xi(ad'-a'd+bc'-b'c)=0,\\
&2N^2r(a^2-b^2+c^2-d^2)+\al r^{\al-1}
\Bigl(\al(\al-2)\xi(aa'-bb')+\al^2\xi^2(aa''-bb'')\\
&\qquad\qquad\qquad\qquad\qquad\qquad\qquad\qquad
\qquad\qquad\quad
-4(a^2-b^2)-\al^2\xi^2(|a'|^2-|b'|^2)\Bigr)'=0,\\
&4N^2r(ab+cd)+\al r^{\al-1}
\Bigl(\al(\al-2)\xi(ab'+a'b)+\al^2\xi^2(ab''+a''b)
-8ab-2\al^2\xi^2a'b'\Bigr)'=0.
\end{aligned}
\right.
\end{equation*}
Taking $\al=2$, we get
\begin{equation}\label{3.10}
\left\{
\begin{aligned}
&ac'-a'c=bd'-b'd,\\
&ad'-a'd=-bc'+b'c,\\
&N^2(a^2-b^2+c^2-d^2)+\Bigl(4\xi^2(aa''-bb''
-|a'|^2+|b'|^2)-4(a^2-b^2)\Bigr)'=0,\\
&N^2(2ab+2cd)+\Bigl(4\xi^2(ab''+a''b-2a'b')
-8ab\Bigr)'=0.
\end{aligned}
\right.
\end{equation}

Let us introduce $\rho(\xi)\geq0,~\delta(\xi)\geq0$ and $\phi(\xi),~\psi(\xi)$ so that
\begin{equation}\label{3.11}
a=\rho\cos\phi,\quad b=\rho\sin\phi,\quad
c=\delta\cos\psi,\quad d=\delta\sin\psi.
\end{equation}
Then the first two equations in \eqref{3.10} become
\begin{equation*}
\left\{
\begin{aligned}
&(\rho\delta'-\delta\rho')\cos(\phi+\psi)
+\rho\d(\phi'-\psi')\sin(\phi+\psi)=0,\\
&(\rho\delta'-\delta\rho')\sin(\phi+\psi)
-\rho\d(\phi'-\psi')\cos(\phi+\psi)=0.
\end{aligned}
\right.
\end{equation*}
which is equivalent to
\begin{equation}\label{3.12}
\left\{
\begin{aligned}
&\rho\delta'-\delta\rho'=0,\\
&\rho\d(\phi'-\psi')=0.
\end{aligned}
\right.
\end{equation}

On the other hand, a direct calculation gives
$$aa''-bb''-|a'|^2+|b'|^2
=(\rho\rho''-|\rho'|^2)\cos 2\phi
-\rho^2\phi''\sin 2\phi,$$
and
$$ab''+a''b-2a'b'
=(\rho\rho''-|\rho'|^2)\sin 2\phi
+\rho^2\phi''\cos 2\phi.$$
Then it is natural to denote
\begin{equation}\label{3.13}
A\eqdef\rho\rho''-|\rho'|^2\andf
B\eqdef\rho^2\phi''.
\end{equation}
Then the last two equations in \eqref{3.10} can be written as
\begin{equation}\label{3.14}
\left\{
\begin{aligned}
&\Bigl(N^2\rho^2+4(\xi^2A-\rho^2)'
-4\xi^2B\cdot2\phi'\Bigr)\cos2\phi\\
&\qquad\qquad
-\Bigl((4\xi^2B)'+4(\xi^2A-\rho^2)\cdot2\phi'\Bigr)
\sin2\phi+N^2\delta^2\cos2\psi=0,\\
&\Bigl(N^2\rho^2+4(\xi^2A-\rho^2)'
-4\xi^2B\cdot2\phi'\Bigr)\sin2\phi\\
&\qquad\qquad
+\Bigl((4\xi^2B)'+4(\xi^2A-\rho^2)\cdot2\phi'\Bigr)
\cos2\phi+N^2\delta^2\sin2\psi=0.
\end{aligned}
\right.
\end{equation}

\subsection{Candidates for the highest mode}\label{subsection3.2} For any $t\in(0,T]$, let us temporarily fix it. Then $u_N$ and $v_N$ are functions of $r$ only.

Recall that the strong solutions to Navier-Stokes equations are analytic whenever $t>0$, which guarantees that $u_N$ and $v_N$ are analytic in $r$ variable.
\begin{align*}
u^r(r,z)=\sum_{k=0}^\infty \phi_k^r(z)r^{2k+1}
\andf u^\th(r,z)=\sum_{k=0}^\infty \phi_k^\th(z)r^{2k+1},
\end{align*}
where $\phi_k^r$ and $\phi_k^\th$ are some smooth functions of $z$. Then near $\xi=0$,
\begin{align*}
a(\xi)=\sum_{k=0}^\infty \Bigl(\f1\pi\int_{\T}\phi_k^r(z)\cos Nz\,dz\Bigr)\xi^{k}
\end{align*}
is also analytic, and the same for $b(\xi),~c(\xi)$ and $d(\xi)$. Hence each of $\rho$ and $\delta$ either vanishes identically or has only isolated zeros on $\R^+$.

As a result, there are three cases to be considered:

{\bf Case 1.} $\rho$ vanishes on $\R^+$.

According to the definition \eqref{3.11}, we have $a=b=0$ on $\R^+$. Then \eqref{3.10} reduces to be
$$N^2(c^2-d^2)=0,\quad 2N^2cd=0.$$
Clearly this implies $c=d=0$. As a result, we actually have $a=b=c=d=0$ on $\R^+$.
\smallskip

{\bf Case 2.} Neither $\rho$ nor $\delta$ vanishes identically on $\R^+$. In this case, all the zero points (if exists) of $\rho$ and $\delta$ are isolated, thus we can divide $\R^+$ into at most countable intervals according to the zero points of $\rho$ and $\d$, such that on each interval, $\rho$ and $\d$ are positive. Let us consider one such interval $I$, in which \eqref{3.12} can be equivalently written as
\begin{equation}\label{rho'}
\left\{
\begin{aligned}
&\f{\rho'}\rho=\f{\delta'}\delta,\\
&\phi'-\psi'=0.
\end{aligned}
\right.
\end{equation}
By \eqref{rho'}, there exist constants $\lambda>0$ and $\phi_0$ such that
$$\d=\lam\rho \andf \psi=\phi+\phi_0
\quad\text{on}\quad I.$$

Substituting these into \eqref{3.11}, we get $c+id=\lambda e^{i\phi_0}(a+ib)$ on $I$.
As $a,~b,~c$ and $d$ are analytic functions, so this equality actually holds on the whole $\R^+$. In particular, the constants $\lam$ and $\phi_0$ do not depend on the choice of the interval $I$, and we have
$$\d=\lam\rho \andf \psi=\phi+\phi_0
\quad\text{whenever}\quad \rho>0.$$
Then on every interval where $\rho>0$, \eqref{3.14} becomes
\begin{equation*}
\left\{
\begin{aligned}
&\Bigl(N^2(1+\lam^2\cos 2\phi_0)\rho^2+4(\xi^2A-\rho^2)'
-4\xi^2B\cdot2\phi'\Bigr)\cos2\phi\\
&\qquad\qquad
-\Bigl(N^2\lam^2\sin 2\phi_0\cdot\rho^2
+(4\xi^2B)'+4(\xi^2A-\rho^2)\cdot2\phi'\Bigr)
\sin2\phi=0,\\
&\Bigl(N^2(1+\lam^2\cos 2\phi_0)\rho^2+4(\xi^2A-\rho^2)'
-4\xi^2B\cdot2\phi'\Bigr)\sin2\phi\\
&\qquad\qquad
+\Bigl(N^2\lam^2\sin 2\phi_0\cdot\rho^2
+(4\xi^2B)'+4(\xi^2A-\rho^2)\cdot2\phi'\Bigr)
\cos2\phi=0,
\end{aligned}
\right.
\end{equation*}
which is equivalent to
\begin{equation}\label{3.16}
\left\{
\begin{aligned}
&\f14N^2(1+\lam^2\cos 2\phi_0)\rho^2+(\xi^2A-\rho^2)'
-\xi^2B\cdot2\phi'=0,\\
&\f14N^2\lam^2\sin 2\phi_0\cdot\rho^2
+(\xi^2B)'+(\xi^2A-\rho^2)\cdot2\phi'=0,
\end{aligned}
\right.
\end{equation}
where $N\in\N^+,~\lambda>0,~\phi_0$ are some constants,
$\rho$ and $\phi$ are the unknowns.

Now let us denote the complex-valued function $$\Phi(\xi)=\xi\rho(\xi) e^{\mathrm i\phi(\xi)},\quad\text{i.~e.}\quad\Phi(\xi)=\xi a(\xi)+i\xi b(\xi),$$
which is still analytic in $\xi$.
From direct calculations, we have
$$\f{\Phi''}{\Phi}
=\f{\xi\rho''+2\rho'-|\phi'|^2\xi\rho}{\xi\rho}
+i
\f{2\phi'\rho+\xi\phi''\rho+2\xi\phi'\rho'}{\xi\rho}.$$
Then it is not difficult to verify that
$$\left(\frac{\Phi''}{ \Phi}\right)'=\frac{(\xi^2A-\rho^2)'
-\xi^2B\cdot2\phi'}{\xi^2\rho^2}
+i\f{(\xi^2B)'+(\xi^2A-\rho^2)\cdot2\phi'}
{\xi^2\rho^2},$$
where $A$ and $B$ are given in \eqref{3.13}. Then in view of \eqref{3.16}, we have
$$\left(\frac{\Phi''}{ \Phi}\right)'=-\frac{C}{\xi^2},\quad\text{where}\quad C=\f14N^2(1+\lam^2\cos 2\phi_0)+i \f14N^2\lam^2\sin 2\phi_0,$$
and thus on each interval where $\rho>0$, there holds
\begin{equation}\label{eqtPhi}
\Phi''=\Bigl(\frac{C}{\xi}+D\Bigr)\Phi
\end{equation}
for some constant $D$. As $\Phi$ is analytic, \eqref{eqtPhi} actually holds on the whole $\R^+$, and the constant $D$ does not depend on the interval.

Before proceeding, let us give two conditions on $\Phi$. We first get
\begin{equation}\label{Phi0}
|\Phi(\xi)|=|\xi||a(\xi)+i b(\xi)|
=\cO(|\xi|)\quad\text{as}\quad\xi\to 0^+,
\end{equation}
where we have used the analyticity of $a$ and $b$.
And the finite-energy gives
\begin{equation}\begin{split}\label{intPhi}
\int_0^{+\infty}\f{|\Phi(\xi)|^2}{\xi}\,d\xi
&=\int_0^{+\infty}\xi \bigl(a^2(\xi)+b^2(\xi)\bigr)\,d\xi\\
&=2\int_0^{+\infty}\bigl(|u^r_N(r)|^2
+|v^r_N(r)|^2\bigr)\,rdr
<\infty.
\end{split}\end{equation}

Then the study of this case is reduced to the following lemma on the ODE \eqref{eqtPhi}.

\begin{lem}\label{lemPhi}
{\sl Let $C,~D\in\C$, and let $\Phi$ be a smooth solution of \eqref{eqtPhi} on $\R^+$ which satisfies \eqref{Phi0} and \eqref{intPhi}. Let us choose the branch of $\sqrt D$ so that $\Re\sqrt D\geq0$. Then $\Phi\equiv0$, unless
$$\Re\sqrt D>0\andf \ell\eqdef-\f{C}{2\sqrt D}\in\N^+.$$
And in this exceptional case, there exists some constant $\beta\in\C$ such that
$$\Phi(\xi)=\beta W_{\ell,\f12}(2\sqrt D\,\xi),$$
and $W_{\ell,\f12}$ is the Whittaker function.
}\end{lem}

\begin{proof}
We divide the proof into several cases.
\smallskip

{\bf Case 2.1:} If $C=0$ and $D=0$.
In this case, the equation \eqref{eqtPhi} degenerates to be $\Phi''=0$, and thus there exists some constants $c_1,~c_2\in\mathbb C$ such that
$$\Phi(\xi)=c_1\xi+c_2.$$
Clearly \eqref{intPhi} guarantees that $c_1=c_2=0$. As a result, we have proved $\Phi\equiv 0$.
\smallskip

{\bf Case 2.2:} If $C=0$ and $D\neq0$. In this case, \eqref{eqtPhi} becomes
$$\Phi''=D \Phi.$$
Then there exists some constants $c_3,~c_4\in\mathbb C$, such that
$$\Phi(\xi)=c_3e^{\sqrt D\xi}+c_4e^{-\sqrt D\xi}.$$
Let $\xi=0$, in view of \eqref{Phi0}, we have $\Phi(0)=0$, which implies $c_4=-c_3$, and thus
$$\Phi(\xi)=c_3\bigl(e^{\sqrt D\xi}-e^{-\sqrt D\xi}\bigr).$$
Next, if $\rm{Re}\sqrt D\neq0$, we have
$$|\Phi(\xi)|\geq|c_3| \bigl(e^{|\rm{Re} \sqrt D|\xi}-e^{-|\rm{Re} \sqrt D|\xi}\bigr).$$
While if $\rm{Re}\sqrt D=0$, namely $\sqrt D=i\rm{Im}\sqrt D\neq0$, we have
$$|\Phi(\xi)|=2|c_3\sin(\rm{Im}\sqrt D \cdot\xi)|.$$
These lower bounds on $|\Phi(\xi)|$, together with the integrable condition \eqref{intPhi}, guarantee that there must be $c_3=0$. As a result, we have proved $\Phi\equiv 0$.
\smallskip

{\bf Case 2.3:} If $C\neq0$ and $D=0$.
Let $z=2\sqrt{C\xi},~ \Phi(\xi)=\sqrt\xi G(z)$, here we choose an appropriate branch of $\sqrt C$ so that $\arg \sqrt{C}\in[0,\pi)$. A direct calculation gives
$$\Phi''(\xi)=\Bigl(\f{1}{2\sqrt\xi}G(z)+G'(z)\sqrt C\Bigr)'=-\f14\xi^{-\f32}G(z)+\f{\sqrt C}{2\xi}G'(z)+\f{C}{\sqrt\xi}G''(z),$$
and \eqref{eqtPhi} becomes
$$G''(z)+\f1zG'(z)-\bigl(1+\f1{z^2}\bigr)G(z)=0,$$
which is the modified Bessel equation, and the corresponding solution is
$$G(z)=c_5 I_1(z)+c_6 K_1(z),$$
where $c_5$ and $c_6$ are some constants to be determined, and $I_1$ and $K_1$ are the modified Bessel functions, see Appendix \ref{appBW} for details. And correspondingly, we have
\begin{equation}\label{c5c6}
\Phi(\xi)=c_5\sqrt\xi I_1(2\sqrt{C\xi})
+c_6\sqrt\xi K_1(2\sqrt{C\xi}).
\end{equation}

By taking $\xi\rightarrow 0^+$ in \eqref{c5c6} and using the asymptotic behavior \eqref{b8}, we get
$$\lim_{\xi\to0^+}\Phi(\xi)=\frac{c_6}{2\sqrt C}.$$
Comparing this with \eqref{Phi0}, we have $c_6=0$, and \eqref{c5c6} reduces to be
\begin{equation}\label{c5c62}
\Phi(\xi)=c_5\sqrt\xi I_1(2\sqrt{C\xi}).
\end{equation}

Then by taking $\xi\rightarrow+\infty$ in \eqref{c5c62} and using the asymptotic behavior \eqref{b9} (note that $\arg(2\sqrt{C\xi})\in[0,\pi)$), we get
$$\Phi(\xi)= \f{c_5\sqrt{\xi}}{2\sqrt{\pi\sqrt{C\xi}}}
\Bigl(e^{2\sqrt{C\xi}}\bigl(1+o(1)\bigr)
+e^{-2\sqrt{C\xi}+\f32\pi i}\bigl(1+o(1)\bigr)\Bigr)
\quad\text{as}\quad\xi
\rightarrow +\infty.$$
If $\Re\sqrt C\neq0$, one of the two exponentials grows like $e^{2|\Re\sqrt C|\sqrt\xi}$, and the other one decays. While if $\Re\sqrt C=0$, namely $\sqrt C=i|C|^{\f12}$, then
$$\f{|\Phi(\xi)|^2}{\xi}
=\f{|c_5|^2}{4\pi|C|^{\f12}}\,\xi^{-\f12}
\Bigl(2-2\sin\bigl(4|C|^{\f12}\sqrt\xi\bigr)
+o(1)\Bigr)\quad\text{as}\quad\xi
\rightarrow +\infty.$$
Thus in both cases, the integrable condition \eqref{intPhi} implies $c_5=0$, so $\Phi\equiv 0$.
\smallskip

{\bf Case 2.4:} If $C,D\ne0$. Choose an appropriate branch of $\sqrt D$ so that $\arg \sqrt{D}\in(-\f{\pi}2,\f\pi2]$ and set $z=2\sqrt D\,\xi$, $\Phi(\xi)=H(z)$. Then \eqref{eqtPhi} becomes
$$
H''(z)+\left(-\frac14-\frac{C}{2\sqrt D\,z}\right)H(z)=0,
$$
which is \eqref{eq:ODEWhi} with $m=\frac12$ and $k=-\frac{C}{2\sqrt D}$. By the Wronskian identity in Appendix \ref{appB2}, its general solution is
$$H(z)=c_7 W_{-\f{C}{2\sqrt D},\f12}(z)+c_8 W_{\f{C}{2\sqrt D},\f12}(-z),$$
where we take $\arg(-z)=\arg z+\pi$ for $\arg z\le0$ and $\arg(-z)=\arg z-\pi$ for $\arg z>0$. In particular, we take the upper boundary value when $z>0$. Thus
\begin{equation}\label{c7c8}
\Phi(\xi)
=c_7 W_{-\frac{C}{2\sqrt D},\frac12}(2\sqrt D\,\xi)
+c_8 W_{\frac{C}{2\sqrt D},\frac12}(-2\sqrt D\,\xi).
\end{equation}
Applying \eqref{c2} gives, as $\xi\to+\infty$,
\begin{equation}\label{c7infty1}
\Phi(\xi)=c_7 e^{-\sqrt D\,\xi}(2\sqrt D\,\xi)^{-\frac{C}{2\sqrt D}}\bigl(1+\cO(\xi^{-1})\bigr)
+c_8e^{\sqrt D\,\xi}(-2\sqrt D\,\xi)^{\frac{C}{2\sqrt D}}\bigl(1+\cO(\xi^{-1})\bigr).
\end{equation}

\noindent{\bf Case 2.4.1:} $-\f\pi2< \arg\sqrt D<\f\pi2$. Since $\Re\sqrt D>0$, in \eqref{c7infty1} the first term decays exponentially and the second grows exponentially. Then \eqref{intPhi} implies $c_8=0$. Thus
$$
\Phi(\xi)=c_7 W_{-\frac{C}{2\sqrt D},\frac12}(2\sqrt D\,\xi).
$$
If $-\frac{C}{2\sqrt D}\notin\N^+$, \eqref{c1} gives
$$
0=\Phi(0)=\frac{c_7}{\Gamma(1+\frac{C}{2\sqrt D})}\quad\Longrightarrow\quad c_7=0.
$$
And when $-\frac{C}{2\sqrt D}\in\N^+$, $\Phi(\xi)$ is a constant multiple of $W_{\ell,\f12}(2\sqrt D\,\xi)$ with $\ell=-\frac{C}{2\sqrt D}\in\N^+$, which gives the exceptional case in the lemma.
\smallskip

\noindent{\bf Case 2.4.2:} $\arg\sqrt D=\frac\pi2$. We can write $\sqrt D=ix$ for some $x>0$.

If in addition $\rm{Re}\f{C}{2\sqrt D}=0$, as $C\neq0$, we can write $\f{C}{2\sqrt D}=iy$ for some $y\in\R\setminus\{0\}$. Then we can use \eqref{c7infty1} to get, as $\xi
\to +\infty$,
\begin{align*}
\Phi(\xi)&=c_7e^{-ix\xi}(2ix\xi)^{-iy}
+c_8e^{ix\xi}(-2ix\xi)^{iy}+\cO(\xi^{-1})\\
&=e^{\f{\pi y}2}
\left(c_7e^{-i(x\xi+y\ln(2x\xi))}
+c_8e^{i(x\xi+y\ln(2x\xi))}\right)
+\cO(\xi^{-1}).
\end{align*}
Take $R_0$ large enough that $x\xi+y\geq \f{x\xi}2$ for $\xi\ge R_0$. Integration by parts gives
\begin{align*}
\int_{R_0}^R\f{e^{2i(x\xi+y\ln(2x\xi))}}{\xi}\,d\xi
&=\frac{e^{2i(x\xi+y\ln(2x\xi))}}{2i(x\xi+y)}
\Big |_{R_0}^R
+\int_{R_0}^R\frac{x e^{2i(x\xi+y\ln(2x\xi))}}{2i(x\xi+y)^2}\,d\xi
 =\cO(1).
\end{align*}
Consequently,
$$
\int_{R_0}^R\frac{|\Phi(\xi)|^2}{\xi}\,d\xi
=e^{\pi y}(|c_7|^2+|c_8|^2)\ln\frac{R}{R_0}+\cO(1).
$$
By \eqref{intPhi}, $c_7=c_8=0$, and thus $\Phi\equiv 0$.

If $\Re\f{C}{2\sqrt D}\ne0$, the moduli of the two terms in \eqref{c7infty1} are comparable to
$\xi^{-\Re\f{C}{2\sqrt D}}$ and $\xi^{\Re\f{C}{2\sqrt D}}$, respectively.
By \eqref{intPhi} the growing term has zero coefficient. Applying \eqref{c1} to the remaining term gives
$$
\begin{aligned}
\Re\f{C}{2\sqrt D}<0:&\quad c_7=0,\quad
0=\Phi(0)=\frac{c_8}
{\Gamma\!\left(1-\f{C}{2\sqrt D}\right)}
\quad\Longrightarrow\quad c_8=0,\\
\Re\f{C}{2\sqrt D}>0:&\quad c_8=0,\quad
0=\Phi(0)=\frac{c_7}
{\Gamma\!\left(1+\f{C}{2\sqrt D}\right)}
\quad\Longrightarrow\quad c_7=0.
\end{aligned}
$$
Hence $\Phi\equiv0$ in Case 2.4.2.
\smallskip

Combining all the above cases, we have completed the proof of Lemma \ref{lemPhi}.
\end{proof}

{\bf Case 3.} $\delta\equiv0$ but $\rho\not\equiv0$ on $\R^+$.
In this case, \eqref{3.12} automatically holds, and \eqref{3.14} directly reduces to \eqref{3.16} with $\lam=0$, on each interval where $\rho$ is positive. Thus this case can be treated exactly the same as Case 2 with $\lam=0$.
In particular, $\rho$ does not vanish means that $\Phi$ does not vanish, then Lemma \ref{lemPhi} implies
$$\Re\sqrt D>0\andf C=-2\ell\sqrt D \quad\text{for some}\quad\ell\in\N^+.$$
However, when $\lam=0$, we have $C=\f14 N^2$, which obviously contradicts the above relations.
Hence this case cannot happen.
\smallskip

We now restore the time variable. Cases 1--3 show that whenever
$\Phi(t,\cdot)\not\equiv0$, there are $\beta(t)\neq0,~\mu(t),~\Re\sigma(t)>0$ and $\ell(t)\in\mathbb N^+$ such that
\begin{equation}\begin{split}\label{topWhit}
&\Phi(t,\xi)=\beta(t)
W_{\ell(t),\f12}(\sigma(t)\xi),
\quad u_N^r(t,r)+iv_N^r(t,r)
=\f{\Phi(t,\xi)}r,\\
\text{and}\quad
u_N^\th&(t,r)+iv_N^\th(t,r)
=\mu(t)\bigl(u_N^r(t,r)+iv_N^r(t,r)\bigr)
\quad\text{with}\quad
\mu^2=-1-\f{4\ell\sigma}{N^2}.
\end{split}\end{equation}

\subsection{Conclusion of the proof}

Let us denote
$$\cI\eqdef\bigl\{t\in(0,T):~u_N^r(t,\cdot)
+iv_N^r(t,\cdot)\not\equiv0\bigr\}.$$
By the previous subsection, $u_N=v_N=0$ for any $t\in(0,T)\setminus\cI$, while for any $t\in\cI$, \eqref{topWhit} holds. We first show that the parameters $\beta(t),~\sigma(t)$ and $\ell(t)$ are smooth on $t$.

\begin{lem}\label{lemtime}
{\sl On each connected component $J$ of $\cI$, the integer $\ell$ is a constant, $\beta(t),~\sigma(t)$ and $\mu(t)$ can be chosen to be smooth on $J$, with $\beta(t)\neq0$ and $\Re\sigma(t)>0$.}
\end{lem}
\begin{proof}
Fix some $t_0\in J$ and $r_0>0$ such that $(u_N^r+iv_N^r)(t_0,r_0)\neq0$. Then near $t_0$,
$$\mu(t)=\f{u_N^\th+iv_N^\th}{u_N^r+iv_N^r}
(t,r_0),\quad C(t)=\f14N^2(1+\mu^2(t)),
\andf
D(t)=\Bigl(\f{\Phi''}{\Phi}-\f{C}{\xi}\Bigr)
(t,r_0^2)$$
are smooth functions of $t$, as $u$ is smooth. Then $\sigma=2\sqrt D$ with $\Re\sqrt D>0$ is also smooth in $t$ and non-zero. Then $\ell=-C/\sigma$ is a continuous function with integer values, which must be a constant on $J$. Finally, \eqref{c4} gives
$$\Phi(t,\xi)=\beta(t)(-1)^{\ell-1}\ell!\,\sigma(t)\,\xi+\cO(\xi^2)\quad\text{as}\quad\xi\to0^+,$$
which implies that $$\beta(t)=\f{(-1)^{\ell-1}}{\ell!\,\sigma(t)}
\pa_r(u_N^r+iv_N^r)(t,0),$$
which is also smooth. This completes the proof of this lemma.
\end{proof}

Now we can use the following lemma, whose proof is postponed to Appendix \ref{appW0}.

\begin{lem}\label{lemW0}
{\sl Fix $N,\ell\in\N^+$. Let $u$ be a smooth solution of \eqref{NSp} with finite expansion \eqref{3.1} on a nonempty open interval $J$, whose highest Fourier coefficients are given by
$$
u_N^r(t,r)+i v_N^r(t,r)
=\frac{\beta(t)}{r}W_{\ell,\frac12}\bigl(\sigma(t)r^2\bigr),
\quad\forall\ t\in J,
$$
where $\beta,\sigma:J\to\mathbb C$ are $C^1(J)$.
Then $u_N=v_N=0$ on $J$.
}
\end{lem}

By Lemma \ref{lemW0}, there must be $\cI=\emptyset$. Thus $u_N=v_N=0$ on $(0,T)$, which contradicts our assumption on $N$. As a result, all the positive Fourier modes vanish, and $u=u_0(t,r)$.
Then the divergence-free condition reads $\pa_r(ru_0^r)r=0$, namely $u_0^r=\f{c(t)}r$, and the smoothness of $u$ forces $c(t)=0$. Thus $u=u_0^\th(t,r)e_\th+u_0^z(t,r)e_z$, and \eqref{axiNS} reduces to
$$\pa_rP_0=\f{(u_0^\th)^2}r,\quad \pa_tu_0^\th-\bigl(\pa_r^2+\f1r\pa_r-\f1{r^2}\bigr)u_0^\th=0,\quad
\pa_tu_0^z-\bigl(\pa_r^2+\f1r\pa_r\bigr)u_0^z=0.$$
Taking the strong $L^2$ trace at $t=0$ gives the asserted form of $u_{\rm in}$. The uniqueness of heat flow gives \eqref{heatsol} up to $T$, and the Weak-strong uniqueness starting at a regular time $\tau\in(0,T)$ gives \eqref{heatsol} for all later times. This completes the proof of Theorem \ref{thm2}.

\section{Another proof of the no swirl case}\label{sec4}

Of course, this no swirl case is a special case of Theorem \ref{thm2}. However, here we would like to present it independently, as it does not need to write the explicit solutions, so we believe it
has more chance to be applied to study the general 3-D case.

In this axisymmetric without swirl case, we have $\delta=0$. Then \eqref{3.14} reduces to be
\begin{equation*}
\left\{
\begin{aligned}
&\Bigl(N^2\rho^2+4(\xi^2A-\rho^2)'
-4\xi^2B\cdot2\phi'\Bigr)\cos2\phi
-\Bigl((4\xi^2B)'+4(\xi^2A-\rho^2)\cdot2\phi'\Bigr)
\sin2\phi=0,\\
&\Bigl(N^2\rho^2+4(\xi^2A-\rho^2)'
-4\xi^2B\cdot2\phi'\Bigr)\sin2\phi
+\Bigl((4\xi^2B)'+4(\xi^2A-\rho^2)\cdot2\phi'\Bigr)
\cos2\phi=0,
\end{aligned}
\right.
\end{equation*}
which is equivalent to
\begin{equation*}
\left\{
\begin{aligned}
&\f14N^2\rho^2+(\xi^2A-\rho^2)'
-\xi^2B\cdot2\phi'=0,\\
&(\xi^2B)'+(\xi^2A-\rho^2)\cdot2\phi'=0.
\end{aligned}
\right.
\end{equation*}
By multiplying the first equation with $\xi^2A-\rho^2$, the second equation with $\xi^2B$, and then adding the two resulting equations together, we get
\begin{equation}\label{f14N2}
\f14N^2\rho^2(\xi^2A-\rho^2)
+\f12\Bigl((\xi^2A-\rho^2)^2
+(\xi^2B)^2\Bigr)'=0.
\end{equation}
Here \eqref{f14N2} is derived on each interval where $\rho>0$. However, at each zero $\xi_0$ of $\rho$, which is the common zero of $a,~b$, factor out their common power of $\xi-\xi_0$ so that the remaining analytic pair does not vanish at $\xi_0$. This pair has a local analytic modulus and phase; multiplying
the modulus by the factored power gives a signed analytic amplitude for
$(a,b)$. Since $\rho^2,~A,~B$ are unchanged under $(\rho,\phi)\mapsto(-\rho,\phi+\pi)$, the left-hand side of \eqref{f14N2} extends real analytically across every such zero. Hence \eqref{f14N2} holds on $\R^+$.

We next determine the boundary terms.
At $\xi=0$, $a,b$ and their derivatives are bounded, and the axis regularity gives $u_N^r(0)=v_N^r(0)=0$. Thus
\begin{equation}\label{xi2A}
\bigl(\xi^2A-\rho^2\bigr)^2\rightarrow\rho^4(0),
\quad\bigl(\xi^2B\bigr)^2\to 0,
\quad\xi^2\rho^3\rho'\rightarrow0,
\quad\xi\rho^4\rightarrow0\quad\text{as}\quad
\xi\rightarrow0^+.
\end{equation}

At $\xi\to\infty$, we first use $u(t)\in H^4(\mathbb R^2\times\mathbb T)$ to get
$$
\sum_{j=0}^2
\Big(r|\partial_r^j u_N^r(r)|^2+r|\partial_r^j v_N^r(r)|^2\Big)\to0\quad\text{as}\quad
r\to\infty.
$$
Next, differentiating $u_N^r(r)=r a(\xi)$, where $\xi=r^2$, gives
$$
2r^2 a'(\xi)=\partial_r u_N^r-\frac{u_N^r}{r},\qquad
4r^3 a''(\xi)=\partial_r^2u_N^r-\frac{3}{r}\partial_r u_N^r
+\frac{3}{r^2}u_N^r.
$$
The same identities hold for $v_N^r,b$. Thus
$$
r|(a,b)|\longrightarrow0,\quad r^2|(a',b')|\longrightarrow0,\quad
r^3|(a'',b'')|\longrightarrow0
\quad\text{as}\quad\xi=r^2\to\infty.
$$
This together with
$$|A|+|B|\leq \sqrt2|(a,b)||(a'',b'')|
   +\sqrt2|(a',b')|^2,\quad
|\rho^3\rho'|=\rho^2|aa'+bb'|
\leq\rho^3|(a',b')|$$
gives
\begin{equation}\label{xi2Ainfty}
(\xi^2 A-\rho^2)^2+(\xi^2 B)^2
  +|\xi^2\rho^3\rho'|+\xi\rho^4\longrightarrow0
\quad\text{as}\quad\xi\to\infty.
\end{equation}

Integrating \eqref{f14N2} over $(0,\infty)$, and using \eqref{xi2A} and \eqref{xi2Ainfty}, we get
$$\f14N^2\int_0^{\infty}\rho^2(\xi^2A-\rho^2)
\,d\xi=\f12\rho^4(0).$$
On the other hand, by integrating by parts, we get
\begin{align*}
\int_0^{\infty}\rho^2(\xi^2A-\rho^2)\,d\xi
&=\int_0^{\infty}\bigl(\xi^2\rho^3\rho''
-\xi^2\rho^2|\rho'|^2-\rho^4\bigr)\,d\xi\\
&=\int_0^{\infty}\bigl(-2\xi\rho^3\rho'
-4\xi^2\rho^2|\rho'|^2-\rho^4\bigr)\,d\xi\\
&=\int_0^{\infty}\bigl(-4\xi^2\rho^2|\rho'|^2
-\f12\rho^4\bigr)\,d\xi.
\end{align*}
Combining these two equalities, we obtain
$$\f12\rho^4(0)+N^2\int_0^\infty
\Bigl(\xi^2\rho^2|\rho'|^2+\f18\rho^4\Bigr)
\,d\xi=0,$$
which clearly implies that $\rho=0$, namely $u^r_N=v^r_N=0$. Then \eqref{3.6} gives $u^z_N=v^z_N=0$. As there is no swirl, the whole $N$-th Fourier mode vanishes. Then the rest of the proof is exactly the same as that of Theorem \ref{thm2}.

\section{The roles of viscosity and finite energy}\label{sec5}

In this section we show that neither viscosity nor the finite-energy
assumption can be dropped in Theorem~\ref{thm2}. In both examples the
velocity is smooth and axisymmetric on $\mathbb R^2\times\mathbb T$.
Its positive axial frequencies can be any prescribed nonempty finite
subset of $\mathbb N^+$, and the zero mode may be present or absent.

We first give each example with only one positive frequency $N$.
To obtain the general case, we choose the radial profiles so that all
the summands of $\psi$ satisfy the same linear equation. We then compute
the pressure.

\medskip
\noindent\textbf{(a) Stationary Euler flows of finite energy.}
Fix $N,\ell\in\mathbb N^+$ and $\sigma>0$. Set
$$
 \psi(r,x_3)=-\frac{1}{N}W_{\ell,\frac12}(\sigma r^2)\sin(Nx_3)
$$
and define
\begin{equation}\label{sec5-euler-velocity}
 u^r=-\frac{\partial_3\psi}{r},\qquad
 u^\theta=-\frac{\sqrt{N^2+4\ell\sigma}}{r}\psi,\qquad
 u^3=\frac{\partial_r\psi}{r}.
\end{equation}
Then
$$
 \partial_r(ru^r)+\partial_3(ru^3)
 =-\partial_r\partial_3\psi+\partial_3\partial_r\psi=0.
$$
By the Whittaker equation \eqref{eq:ODEWhi},
$$
 \left(\partial_r^2-\frac{1}{r}\partial_r\right)
 W_{\ell,\frac12}(\sigma r^2)
 =4\sigma^2r^2 W_{\ell,\frac12}''(\sigma r^2)
 =(\sigma^2r^2-4\ell\sigma)W_{\ell,\frac12}(\sigma r^2).
$$
Consequently,
\begin{equation}\label{sec5-stream}
 \partial_r^2\psi-\frac{1}{r}\partial_r\psi+\partial_3^2\psi
   =(\sigma^2r^2-N^2-4\ell\sigma)\psi .
\end{equation}
Take
$$
 P=-\frac{|u|^2}{2}+\frac{\sigma^2\psi^2}{2},\qquad
 |u|^2=\frac{(\partial_r\psi)^2+(\partial_3\psi)^2+(N^2+4\ell\sigma)\psi^2}{r^2}.
$$
Substituting \eqref{sec5-euler-velocity} into the three components of
$(u\cdot\nabla)u$ and using \eqref{sec5-stream}, we obtain
\begin{align*}
 u^r\partial_r u^r+u^3\partial_3u^r-\frac{(u^\theta)^2}{r}
 &=\frac{\partial_3\psi\,\partial_r\partial_3\psi
           -\partial_r\psi\,\partial_3^2\psi}{r^2}
   -\frac{(\partial_3\psi)^2+(N^2+4\ell\sigma)\psi^2}{r^3}\\
 &=\frac12\partial_r|u|^2-\sigma^2\psi\,\partial_r\psi=-\partial_rP,\\
 u^r\partial_r u^\theta+u^3\partial_3u^\theta+\frac{u^ru^\theta}{r}
 &=-\frac{\sqrt{N^2+4\ell\sigma}}{r}
    (u^r\partial_r\psi+u^3\partial_3\psi)=0,\\
 u^r\partial_r u^3+u^3\partial_3u^3
 &=\frac{\partial_r\psi\,\partial_r\partial_3\psi
           -\partial_3\psi\,\partial_r^2\psi}{r^2}
    +\frac{\partial_r\psi\,\partial_3\psi}{r^3}\\
 &=\frac12\partial_3|u|^2-\sigma^2\psi\,\partial_3\psi=-\partial_3P .
\end{align*}

Moreover, by \eqref{c4}, $W_{\ell,\frac12}(\sigma r^2)$ is a polynomial in $r^2$ times $r^2e^{-\sigma r^2/2}$. Hence the velocity in \eqref{sec5-euler-velocity} is a smooth solution to stationary Euler equations, rapidly decreasing as $r\to\infty$, whose only axial frequencies are $\pm N$.
\smallskip

However, this velocity cannot solve the stationary N-S, even with a different pressure. Indeed, as we have shown, the angular convection vanishes. And \eqref{sec5-stream} implies
$$ (\Delta u)^\theta
 =\left(\pa_r^2+\frac{1}{r}\pa_r
 -\f{1}{r^2}+\pa_3^2\right)u^\theta
 =(\sigma^2r^2-N^2-4\ell\sigma)
 u^\theta\not\equiv0.
$$
Hence even the stationary angular equation
can not hold.
\smallskip

Furthermore, we can prescribe the axial frequencies to be any finite subset of $\mathbb N^+$.
We take $\sigma=\f14$ and replace $\ell$ at frequency $k$ by $\ell_k\eqdef N^2+\ell-k^2$, so that, for every $0\leq k\leq N$, the Whittaker index $\ell_k$ is a positive integer and $k^2+4\sigma\ell_k=N^2+\ell$. Thus each summand of
$$ \psi=c_0 W_{N^2+\ell,\f12}\!\left(\f{r^2}{4}\right)
+\sum_{k=1}^N W_{N^2+\ell-k^2,\f12}
\!\left(\f{r^2}{4}\right)
\bigl(c_k\cos(kx_3)+d_k\sin(kx_3)\bigr),
$$
satisfies \eqref{sec5-stream} with $\sigma=\frac14$, where $c_0$ and $c_k,~d_k$ are some constants. Hence
$$
 \partial_r^2\psi-\frac1r\partial_r\psi+\partial_3^2\psi
 =\left(\frac{r^2}{16}-N^2-\ell\right)\psi .
$$
By the same calculation as above,
$$
 u^r=-\frac{\partial_3\psi}{r},\qquad
 u^\theta=-\frac{\sqrt{N^2+\ell}}{r}\psi,\qquad
 u^3=\frac{\partial_r\psi}{r},\qquad
 P=-\frac{|u|^2}{2}+\frac{\psi^2}{32}
$$
gives a smooth stationary solution to Euler equations with finite energy.
\smallskip

\noindent\textbf{(b) Smooth Navier--Stokes flows of infinite energy.}
Fix $N\in\mathbb N^+$ and $0<q\le N$. Set
$$
 \psi(t,r,x_3)=-\frac{r}{N}e^{-(N^2-q^2)t}I_1(qr)\sin(Nx_3)
$$
and define
\begin{equation}\label{sec5-bessel-velocity}
 u^r=-\frac{\partial_3\psi}{r},\qquad
 u^\theta=-\frac{\sqrt{N^2-q^2}}{r}\psi,\qquad
 u^3=\frac{\partial_r\psi}{r},\qquad P=-\frac{|u|^2}{2},
\end{equation}
which clearly satisfy the divergence-free condition.
By Appendix~\ref{appB1},
$$
 \partial_r I_0(qr)=qI_1(qr),\qquad
 \partial_r\bigl(rI_1(qr)\bigr)=qrI_0(qr),
$$
which gives
\begin{equation}\label{sec5-bessel-stream}
 \partial_r^2\psi-\frac1r\partial_r\psi+\partial_3^2\psi
 =-(N^2-q^2)\psi=\partial_t\psi .
\end{equation}
Substituting \eqref{sec5-bessel-velocity} into the three components of
$(u\cdot\nabla)u$ and using \eqref{sec5-bessel-stream} as in \textup{(a)},
we get
\begin{equation}\begin{split}\label{sec5-bilinear}
u^r\partial_r u^r+u^3\partial_3u^r-\frac{(u^\theta)^2}{r}
&=\frac12\partial_r|u|^2=-\partial_rP,\\
u^r\partial_r u^\theta+u^3\partial_3u^\theta+\frac{u^ru^\theta}{r}
&=-\frac{\sqrt{N^2-q^2}}{r}
(u^r\partial_r\psi+u^3\partial_3\psi)=0,\\
u^r\partial_r u^3+u^3\partial_3u^3
&=\frac12\partial_3|u|^2=-\partial_3P .
\end{split}\end{equation}
On the other hand, direct substitution into \eqref{sec5-bessel-velocity} gives
\begin{align*}
 u^r&=e^{-(N^2-q^2)t}I_1(qr)\cos(Nx_3),\\
 u^\theta&=\frac{\sqrt{N^2-q^2}}{N}e^{-(N^2-q^2)t}I_1(qr)\sin(Nx_3),\\
 u^3&=-\frac{q}{N}e^{-(N^2-q^2)t}I_0(qr)\sin(Nx_3).
 \end{align*}
And the equation \eqref{b4} gives
$$
 \left(\partial_r^2+\frac1r\partial_r-\frac{j^2}{r^2}\right)I_j(qr)
 =q^2 I_j(qr),\qquad j=0,1.
$$
Hence
$$
 \Delta u=-(N^2-q^2)u=\partial_tu,
$$
which together with \eqref{sec5-bilinear} implies that $u$ satisfies N-S.
Moreover, both $I_0(qr)$ and $\frac{1}{r}I_1(qr)$ are analytic in
$r^2$ at zero, so $u$ is indeed a smooth solution to N-S.

On the other hand, by \eqref{b9}, we have $I_1(qr)\sim\frac{e^{qr}}{\sqrt{2\pi qr}}$ as $r\to\infty$. Thus
$$\int_{\mathbb R^2\times\mathbb T}|u^r|^2\,dx
 =2\pi^2e^{-2(N^2-q^2)t}\int_0^\infty r I_1(qr)^2\,dr=\infty .
$$
So this solution is of infinite energy.

At $q=N$ the same calculation gives $u^\theta=0$ and $\partial_tu=\Delta u=0$.
Thus finite energy is still essential even in the no-swirl case to get the desired rigidity.
\smallskip

We can also prescribe the axial frequencies in this example. At each
positive frequency $k\in[1,N]$, take $q=\sqrt{k^2-\frac14}$, so that $k^2-q^2=\frac14$ for any $k$.
Set
$$
 \psi=-r e^{-t/4}\sum_{k=1}^N
 \frac{I_1\!\left(r\sqrt{k^2-\frac14}\right)}{k}
 \bigl(c_k\sin(kx_3)-d_k\cos(kx_3)\bigr)
$$
and define
$$
 u^r=-\frac{\partial_3\psi}{r},\qquad
 u^\theta=-\frac{\psi}{2r},\qquad
 u^3=\frac{\partial_r\psi}{r},\qquad P=-\frac{|u|^2}{2}.
$$
Applying \eqref{sec5-bessel-stream} to each summand, we get
$$
 \partial_r^2\psi-\frac1r\partial_r\psi+\partial_3^2\psi
 =-\frac14\psi=\partial_t\psi .
$$
Thus the preceding calculation gives
$$(u\cdot\nabla)u=\frac12\nabla|u|^2=-\nabla P\andf
 \pa_tu=\Delta u=-\f14u.$$
Hence every nonzero such $u$ is a smooth solution to N-S with infinite energy, and the frequency $k\in[1,N]$ appears if and only if $c_k^2+d_k^2>0$.

To add a zero mode, one can simply use the Galilean transformation to obtain
$$
 u(t,r,x_3-b_0t)+b_0e_3,\quad P(t,r,x_3-b_0t),\quad b_0\in\R\setminus\{0\}.
$$

\appendix

\section{Two special functions}\label{appBW}

In this appendix, we collect some basic facts on the modified Bessel functions and Whittaker functions. These are standard facts, we only list \cite{DLMF, Bessel} for readers' convenience.

\subsection{The modified Bessel functions}\label{appB1}
For $\nu\in\R$ and $z\ne0$ with $|\arg z|<\pi$, the modified Bessel functions on the principal branch are given by
$$I_\nu(z)\eqdef\bigl(\f z2\bigr)^{\nu}\sum_{k=0}^\infty
\f{1}{k!}\f{1}{\Gamma(k+\nu+1)}
\bigl(\f z2\bigr)^{2k},$$
$$K_\nu(z)\eqdef\f\pi2\f{I_{-\nu}(z)-I_{\nu}(z)}
{\sin \nu\pi}\quad\text{for}\quad\nu\notin\Z,
\andf K_n(z)\eqdef\lim_{\nu\rightarrow n}K_\nu(z)\quad\text{for}\quad n\in\Z.$$
It is an immediate consequence of their definitions that $I_\nu(z)$ and $K_\nu(z)$ are solutions of the following so-called modified Bessel equation:
\begin{equation}\label{b4}
f''(z)+\f1z f'(z)-\bigl(1+\f{\nu^2}{z^2}\bigr)f(z)=0,
\end{equation}
and $I_\nu(z)$ and $K_\nu(z)$ are linearly independent since the corresponding Wronskian is
\begin{equation}\label{b5}
W\bigl\{I_\nu(z), K_\nu(z)\bigr\}=-\f1z.
\end{equation}
Thus the general solution of \eqref{b4} can be written in the form
$$f(z)=c_1 I_\nu(z)+c_2 K_\nu(z),
\quad c_1,~c_2\in\C.$$

Next, we mention that, the modified Bessel functions $I_\nu$ and $K_\nu$ satisfy the following asymptotic behaviors. When $z\rightarrow0$ with $|\arg z|<\pi$, we have
\begin{equation}\begin{split}\label{b8}
&I_\nu(z)\sim\f{(z/2)^\nu}{\Gamma(\nu+1)}
\quad\text{for}\quad\nu\neq-1,-2,\cdots,
\quad\text{and}\quad I_{-n}(z)\sim\f{(z/2)^n}{n!}
\quad\text{for}\quad n\in\N^+,\\
&\qquad\qquad\quad
K_0(z)\sim-\ln\bigl(\f z2\bigr),\andf
K_n(z)\sim\f{(n-1)!}2\bigl(\f z2\bigr)^{-n}
\quad\text{for}\quad n\in\N^+.
\end{split}\end{equation}
For fixed $\nu$ and $|z|\to\infty$ in $0\leq\arg z<\pi$, the expansions in \cite[(10.40.2), (10.40.5)]{DLMF} give
\begin{equation}\label{b9}
\begin{aligned}
 I_\nu(z)&=\frac{1}{\sqrt{2\pi z}}\left[
 e^z\bigl(1+\cO(|z|^{-1})\bigr)
 +e^{-z+(\nu+\f12)\pi i}\bigl(1+\cO(|z|^{-1})\bigr)\right],\\
 K_\nu(z)&=\sqrt{\frac{\pi}{2z}}e^{-z}\bigl(1+\cO(|z|^{-1})\bigr).
\end{aligned}
\end{equation}

\subsection{The Whittaker functions}\label{appB2}
When $k+\f12-m\ne 0,-1,-2,\cdots$, the Whittaker functions $W_{k,m}(z)$ can be defined as
$$W_{k,m}(z)=
-e^{-\f z2}z^k\f{\Gamma(k+\f12-m)}{2\pi i}
\int_{\gamma}e^{-t}(-t)^{-k-\f12+m}
\bigl(1+\f{t}z\bigr)^{k-\f12+m}\,dt,\quad
|\arg z|<\pi,$$
where $\gamma$ runs from infinity along the upper bank of the positive real axis, encircles $0$ counterclockwise, and returns to infinity along the lower bank, leaving $-z$ outside. We take $\arg(-t)=-\pi$ on the upper bank and $\arg(-t)=\pi$ on the lower bank, and continue the power of $1+t/z$ from $t=0$.

And when $k+\f12-m= 0,-1,-2,\cdots$, $W_{k,m}(z)$ can be defined as
\begin{equation}
W_{k,m}(z)=e^{-\f z2}z^k\f1{\Gamma(\f12-k+m)}
\int_0^\infty e^{-t}t^{-k-\f12+m}
\bigl(1+\f{t}z\bigr)^{k-\f12+m}\,dt,\quad
|\arg z|<\pi.
\end{equation}

By \cite[(13.14.30)]{DLMF}, the Wronskian with respect to $z$ is
$$
 W\!\left\{W_{k,m}(z),W_{-k,m}(e^{\pm i\pi}z)\right\}=e^{\mp i\pi k}\ne0.
$$
Thus $W_{k,m}(z)$ and $W_{-k,m}(e^{\pm i\pi}z)$ form a fundamental pair for the Whittaker equation
\begin{equation}\label{eq:ODEWhi}
w''(z)+\Bigl(-\frac 14+\frac kz+\f{\f14-m^2}{z^2}\Bigr)w(z)=0.
\end{equation}

When $z\to 0$ with $|\arg z|\leq\pi-\delta$ for some $\delta>0$, $W_{k,\pm\frac 12}(z)$ satisfy the following asymptotic behaviour:
\begin{equation}\label{c1}
W_{k,\pm\frac 12}(z)\sim\begin{cases}\frac 1{\Gamma(1-k)} \quad\text{for}\quad k\notin\mathbb N^+ \\
(-1)^{k-1}k!z \quad\text{for}\quad k\in\mathbb N^+.
\end{cases}
\end{equation}

For fixed $k,m\in\mathbb C$, the large-argument expansion in \cite[(13.19.3)]{DLMF} gives
\begin{equation}\label{c2}
W_{k,m}(z)=e^{-z/2}z^k\bigl(1+\cO_{k,m,\delta}(|z|^{-1})\bigr),
\qquad |z|\to\infty,\quad |\arg z|\le\frac{3\pi}{2}-\delta,
\end{equation}
uniformly for each fixed $0<\delta<\frac{3\pi}{2}$. Here $\arg z$ is continued from the positive real axis, and $z^k=\exp(k(\ln|z|+i\arg z))$ uses the same branch as $W_{k,m}$.
In particular, on the upper and lower sides of the negative real axis, respectively,
$$
W_{k,m}(s e^{\pm i\pi})
=e^{s/2}s^k e^{\pm i\pi k}\bigl(1+\cO_{k,m}(s^{-1})\bigr),
\qquad s\to+\infty .
$$

For each $\ell\in\N^+$, the Whittaker equation and its normalization at infinity give
\begin{equation}\label{c4}
W_{\ell,\f12}(\zeta)=e^{-\zeta/2}\sum_{m=1}^\ell
 \frac{(-1)^{\ell-m}(\ell-1)!\,\ell!}
      {(m-1)!\,m!\,(\ell-m)!}\,\zeta^m.
\end{equation}

\section{Proof of Lemma \ref{lemW0}}\label{appW0}

The equations at frequencies above $N$ first force all positive modes to satisfy the same system near the axis. Their mutual interactions at frequency $N$ can then be absorbed into the pressure. Finally, the viscous terms in the $N$th mode equation give a contradiction.

\subsection{Notations}
The calculations below are on $J$. We write $P$ for the pressure and denote
$$
F_k^\square=u_k^\square+iv_k^\square\quad (1\le k\le N,\ \square=r,\theta,z),\andf
F_k=F_k^r e_r+F_k^\theta e_\th+F_k^z e_z.
$$
Then we have
\begin{equation}\label{expFNr}
u=u_0+\frac12\sum_{k=1}^N
\bigl(F_ke^{-ikz}+\overline{F_k}e^{ikz}\bigr),
\andf F_N^r(t,r)
=\frac{\beta(t)}{r}W_{\ell,\frac12}
\bigl(\sigma(t)r^2\bigr).
\end{equation}
Across the axis, the smooth extensions in $r$
of $F_k^r,F_k^\theta,u_0^\theta$ are odd, while those of $F_k^z,u_0^z$ are even.
Incompressibility gives $u_0^r=0$, and
\begin{equation}\label{eq:div}
F_k^z=-\frac{i}{k}
 \Bigl(\partial_rF_k^r+\frac{F_k^r}{r}\Bigr).
\end{equation}

\subsection{The positive Fourier modes}
Let us first introduce the Gradient conditions: for $m\ne0$,
an axisymmetric amplitude $S=S^r e_r+S^\theta e_\theta+S^z e_z$ satisfies
\begin{equation}\label{eq:gradient}
S e^{-imz}=\nabla\!\left(\frac{iS^z}{m}e^{-imz}\right)
\quad\Longleftrightarrow\quad
\underbrace{S^\theta=0}_{\text{angular condition}},\qquad
\underbrace{\partial_rS^z+imS^r=0}_{\text{radial--axial condition}} .
\end{equation}
For $m>N$, the $m$th coefficients of $\partial_tu$ and $\Delta u$ vanish.
The convection coefficient therefore satisfies \eqref{eq:gradient}.
For $m=2N$ these are exactly the equations already used in
Section~\ref{sec3}.

Fix $t\in J$. If $F_N^r(t,\cdot)\equiv0$, then \eqref{3.6} gives
$F_N^z=0$, and the two equations in \eqref{3.8} give
$(F_N^\theta)^2=0$. Thus the whole $N$th mode vanishes at this $t$.
Suppose instead that $F_N^r$ is not identically zero at some time.
By \eqref{c4}, on a smaller open interval $J'\subset J$,
\begin{equation}\label{eq:active}
 F_N^r=a_0r+\cO(r^3)\quad\text{where}\quad
 a_0=(-1)^{\ell-1}\ell!\,\beta\sigma\ne0 .
\end{equation}
Shrinking $J'$ if necessary, we have $F_N^r\neq0$ on
$J'\times(0,\varepsilon)$ for some $\varepsilon>0$.  As in Case 2 of Subsection \ref{subsection3.2}, \eqref{3.10} gives
$\partial_r\left(\f{F_N^\theta}{F_N^r}\right)=0$.
Denote the ratio by $\mu(t)$. As in the proof of Lemma \ref{lemtime}, evaluation at a fixed $r_0\in(0,\varepsilon)$ shows that $\mu$ is smooth. By \eqref{c4},
$$
 a+ib=\frac{F_N^r}{r}=a_0\left(1-\frac{\ell\sigma}{2}\xi+\cO(\xi^2)\right).
$$
Adding $i$ times the last equation of \eqref{3.10} to the preceding one and taking $\xi\to0^+$ gives
$$
 N^2(1+\mu^2)a_0^2=8a_0(a+ib)'(0)=-4\ell\sigma a_0^2 .
$$
As a result, there holds
\begin{equation}\label{eq:lambda}
 F_N^\theta=\mu(t)F_N^r,\qquad N^2(1+\mu(t)^2)=-4\ell\sigma(t).
\end{equation}

Next, we shall prove by descending induction that on $J'\times(0,\varepsilon)$,
\begin{equation}\label{eq:common}
F_k^\theta=\frac{N\mu}{k}F_k^r,\quad
\partial_r^2F_k^r+\frac{\partial_rF_k^r}{r}-\frac{F_k^r}{r^2}
 =(k^2+N^2\mu^2+\sigma^2r^2)F_k^r,\quad\forall\ 1\leq k\leq N .
\end{equation}

First, in view of \eqref{eq:lambda}, the expression \eqref{expFNr} and the
Whittaker equation \eqref{eq:ODEWhi}, we deduce \eqref{eq:common} for $k=N$.

Now let $1\leq j<N$ and assume \eqref{eq:common} for $j<k\leq N$.
Define
$$
 S_{kj}e^{-i(k+j)z}
 =(F_ke^{-ikz}\cdot\nabla)(F_je^{-ijz})
 +(F_je^{-ijz}\cdot\nabla)(F_ke^{-ikz}).
$$ 
In components,
\begin{equation}\label{eq:pair}
\begin{aligned}
S_{kj}^r={}&F_k^r\partial_r F_j^r+F_j^r\partial_r F_k^r
 -ijF_k^zF_j^r-ikF_j^zF_k^r-\frac{2F_k^\theta F_j^\theta}{r},\\
S_{kj}^\theta={}&F_k^r\partial_r F_j^\theta+F_j^r\partial_r F_k^\theta
 -ijF_k^zF_j^\theta-ikF_j^zF_k^\theta
 +\frac{F_k^\theta F_j^r+F_j^\theta F_k^r}{r},\\
S_{kj}^z={}&F_k^r\partial_r F_j^z+F_j^r\partial_r F_k^z
             -i(k+j)F_k^zF_j^z .
\end{aligned}
\end{equation}
To keep track of precisely what remains to prove for $j$, write
\begin{equation}\label{eq:defects}
\begin{aligned}
E_j&=F_j^\theta-\frac{N\mu}{j}F_j^r,\\
H_j&=\partial_r^2F_j^r+\frac{\partial_rF_j^r}{r}
  -\frac{F_j^r}{r^2}-(j^2+N^2\mu^2+\sigma^2r^2)F_j^r .
\end{aligned}
\end{equation}
In particular
\begin{equation}\label{eqtB9}
 \partial_r\!\left(\partial_r F_j^r+\frac{F_j^r}{r}\right)
 =(j^2+N^2\mu^2+\sigma^2r^2)F_j^r+H_j.
\end{equation}
By substituting $F_k^\theta=\frac{N\mu}{k}F_k^r,
~F_j^\theta=\frac{N\mu}{j}F_j^r+E_j$ and
\eqref{eq:div} into \eqref{eq:pair}, we obtain
\begin{equation}\label{eqtB10}
S_{kj}^\theta=F_k^r\partial_rE_j
-\left[\frac{j}{k}\partial_rF_k^r
+\left(\frac{j}{k}-1\right)
\frac{F_k^r}{r}\right]E_j,
\end{equation}
$$S_{kj}^r=
 \left(1-\frac{j}{k}\right)F_j^r\partial_rF_k^r
 +\left(1-\frac{k}{j}\right)F_k^r\partial_rF_j^r
-\frac{2N^2\mu^2+j^2+k^2}{kjr}F_k^rF_j^r
 -\frac{2N\mu}{kr}F_k^r E_j,$$
and
$$
\begin{aligned}
i S_{kj}^z=&
 \frac{F_k^r}{j}\big[(j^2+N^2\mu^2+\sigma^2r^2)F_j^r+H_j\big]
 +\frac{F_j^r}{k}(k^2+N^2\mu^2+\sigma^2r^2)F_k^r\\
&-\frac{k+j}{kj}
 \left(\partial_rF_k^r+\frac{F_k^r}{r}\right)
 \left(\partial_rF_j^r+\frac{F_j^r}{r}\right)
 \\
={}&\frac{k+j}{kj}\left[(kj+N^2\mu^2+\sigma^2r^2)F_k^r F_j^r
 -\left(\partial_rF_k^r+\frac{F_k^r}{r}\right)
  \left(\partial_rF_j^r+\frac{F_j^r}{r}\right)\right]+\frac{F_k^rH_j}{j}.
\end{aligned}
$$
Then we use \eqref{eqtB9} to differentiate $iS_{kj}^z/(k+j)$ to get
\begin{align*}
\frac{i}{k+j}\partial_rS_{kj}^z={}&
 \left(1-\frac{j}{k}\right)F_j^r\partial_rF_k^r
 +\left(1-\frac{k}{j}\right)F_k^r\partial_rF_j^r
 -\frac{2N^2\mu^2+j^2+k^2}{kjr}F_k^rF_j^r\\
 &-\frac{1}{kj}\left(\partial_rF_k^r+\frac{F_k^r}{r}\right)H_j
 +\frac{\partial_r(F_k^rH_j)}{j(k+j)}.
\end{align*}
Thus the difference in the radial--axial condition is
\begin{equation}\label{eq:residual}
 S_{kj}^r-\frac{i}{k+j}\partial_r S_{kj}^z
 =-\frac{2N\mu F_k^r E_j}{kr}
 +\frac{1}{kj}\left(\partial_rF_k^r+\frac{F_k^r}{r}\right)H_j
 -\frac{\partial_r(F_k^rH_j)}{j(k+j)}.
\end{equation}
If $E_j=H_j=0$, the two conditions in \eqref{eq:gradient} hold and the
formula for $iS_{kj}^z$ gives the scalar potential explicitly:
\begin{equation}\label{eq:pairgradient}
 S_{kj}e^{-i(k+j)z}
 =\nabla\!\left[\left(F_k\cdot F_j
       +\frac{\sigma^2r^2F_k^rF_j^r}{kj}\right)e^{-i(k+j)z}\right],
\end{equation}

At frequency $m=N+j$, all contributing pairs $(k,l)$ have positive indices. Moreover,
$$
 k+l=N+j,\quad k,l\leq N,\quad (k,l)\neq(N,j),~(j,N)
 \quad\Longrightarrow\quad k>j,\quad l>j.
$$
Their contributions are gradients by \eqref{eq:pairgradient}.
Hence $S_{Nj}$ itself must satisfy both conditions in \eqref{eq:gradient}.
By \eqref{eqtB10} with $k=N$, the angular condition for $S_{Nj}$ reads
$$
0=F_N^r\partial_rE_j-
 \left[\frac{j}{N}\partial_rF_N^r+
 \left(\frac{j}{N}-1\right)\frac{F_N^r}{r}\right]E_j .
$$
For fixed $t\in J'$, choose a continuous logarithm of $F_N^r$ on $(0,\varepsilon)$. Integration gives
$$
 E_j=\mathrm{constant}\cdot (F_N^r)^{\frac jN} r^{\frac jN-1}.
$$
At the axis $E_j=\cO(r)$ by
smoothness, whereas by \eqref{eq:active}, we have
$$
 \left|(F_N^r)^{\frac jN}r^{\frac jN-1}\right|
 \sim |a_0|^{\frac jN}r^{\frac{2j}{N}-1}\quad\text{as}\quad r\to0^+ .
$$
Since $\frac{2j}{N}-1<1$, the constant must be zero. Thus $E_j=0$.

With $E_j=0$, the radial--axial condition for $S_{Nj}$ and
\eqref{eq:residual} give
$$
\begin{aligned}
0&=-j(N+j)\left(S_{Nj}^r-\frac{i}{N+j}\partial_r S_{Nj}^z\right)\\
 &=\partial_r(F_N^rH_j)
  -\frac{N+j}{N}\left(\partial_rF_N^r+\frac{F_N^r}{r}\right)H_j\\
 &= F_N^r\partial_rH_j-
 \left[\frac{j}{N}\partial_rF_N^r+
        \left(\frac{j}{N}+1\right)\frac{F_N^r}{r}\right]H_j .
\end{aligned}
$$
For fixed $t\in J'$, integration on $(0,\varepsilon)$ gives
$$
 H_j=\mathrm{constant}\cdot (F_N^r)^{\frac jN} r^{\frac jN+1}.
$$
If $F_j^r=c_1r+c_3r^3+\cO(r^5)$, then by using \eqref{eq:defects}, we have
\begin{equation}\label{eqtB13}
H_j=\bigl(8c_3-(j^2+N^2\mu^2)c_1\bigr)r
+\cO(r^3).
\end{equation}
On the other hand, by \eqref{eq:active}, we have
$$
 \left|(F_N^r)^{\frac jN}r^{\frac jN+1}\right|
 \sim |a_0|^{\frac jN}r^{1+\frac{2j}{N}}\quad\text{as}\quad r\to0^+,\quad\text{where}\quad 1<1+\frac{2j}{N}<3,
$$
which contradicts to \eqref{eqtB13} unless the constant is zero.
Hence $H_j=0$ on $(0,\varepsilon)$, and \eqref{eq:common} holds for $j$. Now we have proved \eqref{eq:common} by induction.

\subsection{The equation of the highest mode.}
Let $p_N$ denote the pressure amplitude
$$
p_N(t,r)=\frac1\pi\int_0^{2\pi}
p(t,r,z)e^{iNz}\,dz=P_N(t,r)+iQ_N(t,r).
$$
At frequency $N$, no positive--negative pair is possible. For
$k+j=N$ with $k,j>0$, the sum of the two ordered convection terms gives the potential given by \eqref{eq:pairgradient}.
Thus we may use the following modified pressure amplitude to absorb these terms:
\begin{equation}\label{eq:pressure}
\widetilde p_N=p_N+\frac14
 \sum_{\substack{k,j\ge1\\k+j=N}}
 \left(F_k\cdot F_j+\frac{\sigma^2r^2F_k^rF_j^r}{kj}\right).
\end{equation}
Since $u_0^r=0$, the interaction of the
mean with the $N$th mode has amplitude
$$
\begin{aligned}
&
e^{iNz}\big((u_0\cdot\nabla)(F_Ne^{-iNz})
       +(F_Ne^{-iNz}\cdot\nabla)u_0\big)\\
&\qquad=-iNu_0^zF_N+
 \left(-\frac{2u_0^\theta F_N^\theta}{r},
 F_N^r\left(\partial_ru_0^\theta+\frac{u_0^\theta}{r}\right),
 F_N^r\partial_ru_0^z\right).
\end{aligned}
$$
Then we can get the three $N$-mode equations:
\begin{equation}\label{eq:three}
\begin{aligned}
\partial_tF_N^r-iNu_0^zF_N^r
 -\frac{2u_0^\theta F_N^\theta}{r}+\partial_r\widetilde p_N
 &=\partial_r^2F_N^r
 +\frac{\partial_rF_N^r}{r}-\frac{F_N^r}{r^2}-N^2F_N^r,\\
\partial_tF_N^\theta-iNu_0^zF_N^\theta
 +F_N^r\left(\partial_ru_0^\theta+\frac{u_0^\theta}{r}\right)
 &=\partial_r^2F_N^\theta
 +\frac{\partial_rF_N^\theta}{r}-\frac{F_N^\theta}{r^2}-N^2F_N^\theta,\\
\partial_tF_N^z-iNu_0^zF_N^z
+F_N^r\partial_ru_0^z-iN\widetilde p_N
 &=\partial_r^2F_N^z
 +\frac{\partial_rF_N^z}{r}-N^2F_N^z.
\end{aligned}
\end{equation}
By our assumption, $F_N^r\neq0$ on
$J'\times(0,\varepsilon)$, thus we can set
\begin{equation}\label{eq:Psi}
\Psi=\frac{\partial_tF_N^r}{F_N^r}-\sigma^2r^2-N^2\mu^2.
\end{equation}
By using this notation, together with \eqref{eq:div} and \eqref{eq:common}, \eqref{eq:three} become
\begin{equation}\label{eq:mean}
\begin{aligned}
&\frac{\partial_r\widetilde p_N}{F_N^r}
=-\bigl(\Psi-iNu_0^z\bigr)
   +\frac{2\mu u_0^\theta}{r},\\
\mu\bigl(&\Psi-iNu_0^z\bigr)+\partial_t\mu
=-\left(\partial_ru_0^\theta+\frac{u_0^\theta}{r}\right)\\
-\frac{i}{N}\Bigl(
 \partial_r(F_N^r\Psi)+&\frac{F_N^r\Psi}{r}\Bigr)
-u_0^z\Bigl(\partial_rF_N^r+\frac{F_N^r}{r}\Bigr)
+F_N^r\partial_ru_0^z-iN\widetilde p_N=0.
\end{aligned}
\end{equation}
The last equation in \eqref{eq:mean} gives
$$\frac{\widetilde p_N}{F_N^r}=-\frac1{N^2}\left[
 \partial_r(\Psi-iNu_0^z)
 +\left(\frac{\partial_rF_N^r}{F_N^r}+\frac1r\right)
    (\Psi-iNu_0^z)+2iN\partial_ru_0^z\right].$$
Multiplying by $F_N^r$, differentiating in $r$ and using \eqref{eq:common} gives
$$
\begin{aligned}
-N^2\frac{\partial_r\widetilde p_N}{F_N^r}
={}&\partial_r^2(\Psi-iNu_0^z)
 +\left(2\frac{\partial_rF_N^r}{F_N^r}+\frac1r\right)
    \partial_r(\Psi-iNu_0^z)\\
&+(\sigma^2r^2+N^2+N^2\mu^2)(\Psi-iNu_0^z)
 +2iN\left(\partial_r^2u_0^z
      +\frac{\partial_rF_N^r}{F_N^r}\partial_ru_0^z\right).
\end{aligned}
$$
Substituting the first equation of \eqref{eq:mean} and cancelling $N^2$ terms, we get
$$\partial_r^2\Psi
+\Bigl(2\frac{\partial_rF_N^r}{F_N^r}+\frac1r\Bigr)\partial_r\Psi
 +(\sigma^2r^2+N^2\mu^2)(\Psi-iNu_0^z)
 +iN\Bigl(\partial_r^2u_0^z-\frac{\partial_ru_0^z}{r}\Bigr)
 +\frac{2N^2\mu u_0^\theta}{r}=0.
$$
Finally, the second equation of \eqref{eq:mean} gives
$$N^2\mu^2(\Psi-iNu_0^z)=-N^2\mu\partial_t\mu
-N^2\mu\left(\partial_ru_0^\theta
+\frac{u_0^\theta}{r}\right),
$$
so
\begin{equation}\label{eq:compat}
\begin{aligned}
\partial_r^2\Psi
 +\left(2\frac{\partial_rF_N^r}{F_N^r}+\frac1r\right)\partial_r\Psi
&+\sigma^2r^2(\Psi-iNu_0^z)-N^2\mu\partial_t\mu\\
&+iN\left(\partial_r^2u_0^z-\frac{\partial_ru_0^z}{r}\right)
 -N^2\mu\left(\partial_ru_0^\theta
 -\frac{u_0^\theta}{r}\right)=0.
\end{aligned}
\end{equation}

\subsection{The contradiction.}
Near the axis write
$$
F_N^r=a_0r+a_1r^3+\cO(r^5),
\qquad
\Psi=b_0+b_1r^2+\cO(r^4).
$$
Comparing the coefficients of $r$ in the radial equation of \eqref{eq:common} at $k=N$ and using \eqref{eq:lambda}, we get
$8a_1=-4\ell\sigma a_0$. And then comparing the coefficients of $r^2$ in \eqref{eq:Psi}, we get
\begin{equation}\label{eqtB19}
b_1=\partial_t\left(\frac{a_1}{a_0}\right)
-\sigma^2=\partial_t\left(-\frac\ell2\sigma\right)
-\sigma^2
 =-\frac\ell2\partial_t\sigma-\sigma^2.
\end{equation}
On the other hand, there holds
$$
\frac{\partial_rF_N^r}{F_N^r}=\frac1r+\cO(r),\qquad
\partial_r^2u_0^z-\frac{\partial_ru_0^z}{r}=\cO(r^2),\qquad
\partial_ru_0^\theta-\frac{u_0^\theta}{r}=\cO(r^2).
$$
Taking $r\to0$ in \eqref{eq:compat} and differentiating
\eqref{eq:lambda}, we obtain
$$
8b_1-N^2\mu\partial_t\mu=0,
\qquad
N^2\mu\partial_t\mu=-2\ell\partial_t\sigma,
$$
which together with \eqref{eqtB19} gives
\begin{equation}\label{eq:axis}
\partial_t\sigma=-\frac{4\sigma^2}{\ell},
\qquad b_1=\sigma^2,
\qquad N^2\mu\partial_t\mu=8\sigma^2.
\end{equation}

Next, $F_N^r\neq0$ on $J'\times(0,\varepsilon)$ implies $\sigma\neq0$ on $J'$. Then \eqref{eq:axis} implies $\mu\neq0$ on $J'$. In fact
$\operatorname{Re}\mu\ne0$ on $J'$. Otherwise at a time where
$\operatorname{Re}\mu=0$, \eqref{eq:lambda} gives $\sigma\in\mathbb R$.
Taking the imaginary part of the second equation in \eqref{eq:mean}
at that time gives
$$
 (\operatorname{Im}\mu)\operatorname{Re}\Psi
       +\operatorname{Im}(\partial_t\mu)=0.
$$
As $\operatorname{Im}\mu\ne0$, the $r^2$ coefficient gives
$\operatorname{Re}b_1=0$, whereas $b_1=\sigma^2>0$, a contradiction.

We have shown that $\operatorname{Re}\mu\ne0$ on $J'$. Taking the imaginary and real parts of the second equation in \eqref{eq:mean} now gives
\begin{equation}\label{eq:real}
u_0^z=\frac{\operatorname{Im}(\mu\Psi+\partial_t\mu)}
 {N\operatorname{Re}\mu},\qquad
\partial_r(ru_0^\theta)
=-\frac{|\mu|^2}{\operatorname{Re}\mu}\,r
 \operatorname{Re}\left(\Psi+\frac{\partial_t\mu}{\mu}\right).
\end{equation}
Fix $t\in J'$. By \eqref{c4} and \eqref{eq:Psi}, both
$\frac{\partial_rF_N^r}{F_N^r}$ and $\Psi$ are rational functions of $r$. Then \eqref{eq:real} gives rationality of
$u_0^z$ and $\partial_ru_0^\theta+u_0^\theta/r$. And then \eqref{eq:compat} gives rationality of
$\partial_ru_0^\theta-u_0^\theta/r$, since $\mu\ne0$. As a result, $ru_0^\theta$ is rational as well since
$$
ru_0^\theta=\frac{r^2}{2}
\Bigl(\bigl(\partial_ru_0^\theta
+\frac{u_0^\theta}{r}\bigr)
-\bigl(\partial_ru_0^\theta
-\frac{u_0^\theta}{r}\bigr)\Bigr).
$$
The derivative of this rational expression agrees with the rational expression for $\partial_r(ru_0^\theta)$ in
\eqref{eq:real} on $(0,\varepsilon)$. Hence these two rational functions are identical.

Since the derivative of a rational function has zero coefficient of $r^{-1}$
in its Laurent expansion at infinity, we know this holds for the expression for $\partial_r(ru_0^\theta)$ in
\eqref{eq:real}. Let us calculate this coefficient. The two leading coefficients of the polynomial in \eqref{c4} give
$$
W_{\ell,\f12}(\zeta)
=e^{-\zeta/2}\zeta^\ell
 \left(1-\frac{\ell(\ell-1)}{\zeta}+\cO(\zeta^{-2})\right).
$$
Using this polynomial yields
$$
\Psi=-\left(\frac{\partial_t\sigma}{2}+\sigma^2\right)r^2
+\frac{\partial_t\beta}{\beta}
+\ell\frac{\partial_t\sigma}{\sigma}-N^2\mu^2
+\ell(\ell-1)\frac{\partial_t\sigma}{\sigma^2}\frac1{r^2}
 +\cO(r^{-4}).$$
By \eqref{eq:axis} the coefficient of $r^{-2}$ is $-4(\ell-1)$,
which is real. Comparing the $r^{-1}$ coefficients in the second
identity of \eqref{eq:real} gives
$$
0=\frac{4|\mu|^2}{\operatorname{Re}\mu}(\ell-1)
\quad\Longrightarrow\quad \ell=1 .
$$
Now $W_{1,\f12}(\zeta)=\zeta e^{-\zeta/2}$, so \eqref{eq:Psi} and
\eqref{eq:axis} give the exact identities
$$\frac{\partial_rF_N^r}{F_N^r}=\frac1r-\sigma r,\andf
\Psi=b_0+\sigma^2 r^2.$$
By \eqref{eq:real}, $u_0^z\in\operatorname{span}_{\R}\{1,r^2\}$ and $u_0^\theta\in\operatorname{span}_{\R}\{r,r^3\}$.
In \eqref{eq:compat} only $\sigma^2r^2(\Psi-iNu_0^z)$
can contain an $r^4$ term, so its coefficient must vanish. Hence
the $r^2$ coefficient of $\Psi-iNu_0^z$ is zero.
Since $u_0^z$ is real and the $r^2$ coefficient of $\Psi$ is $\sigma^2$, this implies $\operatorname{Re}(\sigma^2)=0$.

On the other hand, \eqref{eq:axis} becomes
$\partial_t\sigma=-4\sigma^2$, which together with the fact that $\sigma\neq0$ on $J'$ gives $\sigma(t)=\f1{4t+C}$ for some constant $C$, which clearly contradicts to $\operatorname{Re}(\sigma^2)=0$.
\smallskip

As a result, $F_N^r$ vanishes identically on $J$. As shown above,
this implies $F_N^\theta=F_N^z=0$. Hence $u_N=v_N=0$ on $J$. This completes the proof of this lemma.

\section*{Acknowledgment}

P. Zhang is partially supported by the National Key R\&D
Program of China under Grant 2021YFA1000800 and the National
Natural Science Foundation of China under Grants 12421001,
12494542 and 12288201. Y. Liu is partially supported by the National
Natural Science Foundation of China under Grant 12494542. X. Li is supported by PRIN 2022 “Turbulent effects vs Stability in Equations from Oceanography” (TESEO), project number 2022HSSYPN.

\subsection*{Declaration of AI use}
The authors gratefully acknowledge ChatGPT, whose contribution to this work was limited to constructing the counterexamples in Section \ref{sec5}, and completing some details of the proof of Lemma \ref{lemW0}. This problem was raised by the authors. All ideas and proof strategies, as well as all the detailed proofs in the remaining part of the paper, were developed by the authors themselves. The authors take full responsibility for all mathematical arguments and the final content of the paper.

\end{document}